\documentclass[11pt]{amsart}
\usepackage[a4paper,margin=1in]{geometry}

\usepackage{amsmath,amssymb,amsthm}
\usepackage{mathtools,mathrsfs}
\usepackage{enumitem}
\usepackage{microtype}
\usepackage{xcolor}
\usepackage{hyperref}
\hypersetup{colorlinks=true, linkcolor=blue,
            citecolor=blue, urlcolor=blue}

\allowdisplaybreaks[3]
\numberwithin{equation}{section}
\setlist{itemsep=0.2em, topsep=0.35em}

\newtheorem{theorem}{Theorem}[section]
\newtheorem{proposition}[theorem]{Proposition}
\newtheorem{lemma}[theorem]{Lemma}

\theoremstyle{definition}
\newtheorem{remark}[theorem]{Remark}

\newcommand{\Om}{\Omega}
\newcommand{\eps}{\varepsilon}
\newcommand{\norm}[1]{\left\lVert #1\right\rVert}
\newcommand{\abs}[1]{\left\lvert #1\right\rvert}
\newcommand{\Lzero}{L_0}

\title[Global estimates for penalized obstacle problems]{Global $W^{2, \infty}$ Estimates for the Penalized Bilateral Obstacle Problem}

\author{Lili Du}
\address{Department of Mathematics, Sichuan University, Chengdu 610064, P. R. China}
\email{dulili@scu.edu.cn}

\author{Xu Tang}
\address{School of Mathematical Sciences, Fudan University, Shanghai 200433, P. R. China}
\email{tang\_xu@fudan.edu.cn}

\thanks{\textsuperscript{*}Corresponding author: Xu Tang (tang\_xu@fudan.edu.cn).}


\date{}

\begin{document}

\begin{abstract}
The bilateral obstacle problem is a variational inequality in which
the unknown lies between two prescribed functions. The theory of
variational inequalities, developed by Fichera and Stampacchia
in the 1960s, arose in part from the Signorini contact problem of
elastostatics. Obstacle problems have since found applications in
perfect plasticity, optimal stopping games and the pricing of
American options.

In the penalized problem, we divide each of the two gaps by
\(\varepsilon>0\) before applying a convex nondecreasing function.
For penalties growing linearly at positive infinity, Koike obtained
uniform bounds for the solutions and both penalties, a global
\(W^{2,p}\) estimate for every finite \(p>1\) and an interior
\(W^{2,\infty}\) estimate. To extend the latter estimate up to the
boundary, however, Koike assumed that the mixed coefficients
\(a_{in}\) vanish on the flattened boundary for \(1\le i<n\).
Koike's survey (Springer Proc. Math. Stat., vol.~346,
pp.~205--243, 2021) left open the question of removing this assumption.

In the present work, we give a positive answer to this open question,
retaining the \(C^2\) regularity of the coefficients and data. More precisely,
we prove a global \(W^{2,\infty}\) estimate with a constant
independent of both \(\varepsilon\) and the penalty profile.
Moreover, we impose no growth condition on the penalty at positive
infinity. To prove this estimate, we retain the mixed
term \(2\sum_{i=1}^{n-1}a_{in}u_{in}\) in the boundary equation
and choose the cutoff function so that its derivative in the
oblique direction determined by this term vanishes on the flattened
boundary. Tangential differentiation of the boundary equation
then eliminates the third derivatives from the boundary Bernstein
argument. In the interior, convexity allows us to absorb the
two penalty terms without uniform bounds on their first or
second derivatives.
\end{abstract}

\maketitle

\setcounter{tocdepth}{2}
\tableofcontents

\section{Introduction}\label{sec:introduction}

\subsection{The bilateral obstacle problem and its penalization}\label{ssec:model}

In the bilateral obstacle problem the unknown is required to lie
between two given functions, either of which it may meet in the
interior of the domain. The theory of variational inequalities goes back
to the work of Fichera and Stampacchia in the 1960s. More precisely,
Fichera \cite{Fic64} formulated the Signorini problem of elastostatics
as a variational inequality, whereas Stampacchia \cite{Sta64} extended
the Lax--Milgram theorem to closed convex sets in Hilbert spaces.
For a symmetric coercive bilinear form, as in the classical obstacle
problem, the
variational inequality of Lions and Stampacchia \cite{LS67} amounts
to minimizing an energy over the admissible set. The classical theory and its
applications to contact mechanics, perfect plasticity, reflecting diffusions,
Dynkin games, and the pricing of American options are collected in the
monographs \cite{Lio69,DL72,KS00,Rod87}.

Fix a bounded domain \(\Omega\subset\mathbb R^n\) with \(C^4\) boundary, and
let two functions $\varphi\le\psi$ be given, which are called the lower and
upper obstacles. We write \(H^1_0(\Omega)=W^{1,2}_0(\Omega)\)
for the Sobolev space of functions in \(H^1(\Omega)\) with zero
trace on \(\partial\Omega\). For a single upper obstacle the
admissible class is the closed convex set
\begin{equation}\label{eq:intro-K-upper}
  K^\psi=\{v\in H^1_0(\Omega)\mid v\le\psi\ \text{a.e. in }\Omega\},
\end{equation}
whereas, if the lower obstacle is prescribed as well, the admissible
class becomes
\begin{equation}\label{eq:intro-K-bilateral}
 K^\psi_\varphi
 =\{v\in H^1_{0}(\Omega)\mid
  \varphi\le v\le\psi\ \text{a.e. in }\Omega\}.
\end{equation}
Minimizing a quadratic energy over \(K^\psi_\varphi\) gives one form of the
bilateral obstacle problem. More generally, we shall consider the
linear elliptic operator in nondivergence form given by
\begin{equation}\label{eq:intro-L}
 Lu=-\operatorname{Tr}(AD^2u)+\langle b,Du\rangle+cu
    =-a_{ij}u_{ij}+b_i u_i+cu,
\end{equation}
where \(A=(a_{ij})\) is symmetric, \(b=(b_1,\ldots,b_n)\) and
\(\langle\cdot,\cdot\rangle\) is the Euclidean inner product.
With \(\partial_i=\partial/\partial x_i\), we write
\(Du=(u_i)=(\partial_i u)\) and \(D^2u=(u_{ij})=(\partial_i\partial_j u)\)
for the gradient and Hessian of \(u\), respectively.
We sum over repeated indices in \eqref{eq:intro-L}.
For an \(n\times n\) matrix \(M=(m_{ij})\), the trace and the
Frobenius norm are given by
\[
 \operatorname{Tr}(M) = \sum_{i=1}^n m_{ii}
 \qquad\text{and}\qquad
 |M|^2 = \sum_{i,j=1}^n m_{ij}^2 .
\]
For instance, if the energy is
\[
 \int_\Omega\left(\frac12\langle ADv,Dv\rangle+\frac12 cv^2-fv\right)\,dx,
\]
then on integrating by parts as in \cite[p.~208]{Koi21} we have
\[
 b_i=-\sum_{j=1}^n\partial_j a_{ij}\qquad\text{for }1\le i\le n.
\]
In \eqref{eq:intro-L}, however, we impose no such relation between
the first and second order coefficients.
Subject to \(\varphi\le u\le\psi\) and \(u|_{\partial\Omega}=0\), the
strong formulation of the problem is
\begin{equation*}
\begin{cases}
 Lu=f    &\text{a.e. in }\{\varphi<u<\psi\},\\
 Lu\ge f &\text{a.e. on }\{u=\varphi<\psi\},\\
 Lu\le f &\text{a.e. on }\{\varphi<u=\psi\},
\end{cases}
\end{equation*}
where no sign is prescribed for \(Lu-f\) at points at which the two
obstacles coincide. Since the second derivatives need not be continuous
across the free boundary \(\Omega\cap\partial\{\varphi<u<\psi\}\),
the best regularity one can in general expect is \(W^{2,\infty}(\Omega)\), or equivalently
\(C^{1,1}(\overline\Omega)\).

For the regularity of solutions of variational inequalities we
refer to \cite{BS68,LS69} and, in particular, to
\cite{BK74,Jen80,Sch82,Ger85,Lie89} for estimates up to the
boundary. More recent results on the double obstacle problem
can be found in \cite{LPS19,Saf21,LP23}. As regards the penalized
equations, Lindgren \cite{Lin10} obtained a bound for the second
derivatives up to the flat boundary of a half ball in the case of
the Laplacian and a single obstacle. For the rate of convergence of
the penalized solutions we refer to \cite{KKN18}.

When both obstacles are present, we have to estimate two penalty
terms, although only their difference occurs in the equation.
More precisely, given a convex nondecreasing function
\(\beta\) vanishing on \((-\infty,0]\), we put
\(\beta_\varepsilon(t)=\beta(t/\varepsilon)\) for \(\varepsilon>0\)
and consider the Dirichlet problem
\begin{equation}\label{eq:intro-penalty}
  \begin{cases}
 Lu^\varepsilon+\beta_\varepsilon(u^\varepsilon-\psi)
      -\beta_\varepsilon(\varphi-u^\varepsilon)=f&\text{in }\Omega,\\
 u^\varepsilon=0&\text{on }\partial\Omega,
 \end{cases}
\end{equation}
where we assume that \(\varphi\le0\le\psi\) on \(\partial\Omega\).
Since the obstacles are ordered, the lower penalty vanishes
wherever \(u^\varepsilon>\psi\), whereas the upper one vanishes
wherever \(u^\varepsilon<\varphi\). In particular, the two penalties
in \eqref{eq:intro-penalty} cannot be positive at the same point.

As we shall see after Lemma~\ref{lem:lower-order}, if \(\beta\not\equiv0\) is fixed
and satisfies \ref{ass:beta} below, the strong solutions of
Theorem~\ref{thm:global} converge to the solution of the bilateral
problem as \(\varepsilon\to0\). Before passing to the limit, however, we wish to
establish the estimate
\begin{equation}\label{eq:intro-target}
 \sup_{0<\varepsilon<1}\|u^\varepsilon\|_{W^{2,\infty}(\Omega)}<\infty,
\end{equation}
with a bound that remains uniform as the fixed boundary is approached.

\subsection{The open question and the main result}\label{ssec:open-question}
When the penalty grows linearly at positive infinity, Koike
\cite{Koi21} obtains bounds for \(u^\varepsilon\) and for both penalty
terms in \eqref{eq:intro-penalty} which are uniform in \(\varepsilon\).
Moreover, both the global \(W^{2,p}\) estimate for \(1<p<\infty\)
and the interior \(W^{2,\infty}\) estimate are uniform in this
parameter. To obtain the same estimate up to the boundary, however,
Koike used a boundary argument due to Ishii and Koike \cite{IK83}
for equations with a gradient constraint. In this argument the
mixed coefficients are assumed to vanish after the boundary has
been flattened, since otherwise the normal differentiation of
the auxiliary function leaves terms involving third derivatives.
In \cite[Proposition~2.8]{Koi21} Koike gives a further change
of variables for \(A\in C^{3,\alpha}\) under which
the mixed coefficients vanish on the boundary. In our notation
the condition used in \cite[Theorem~2.6]{Koi21} takes the form
\begin{equation}\label{eq:intro-splitting}
 a_{in}=0\quad\text{on the flat boundary}
 \quad\text{for }1\le i<n.
\end{equation}
With the coefficients still of class \(C^2\), Koike thus raised
the following {\it{open question}} concerning \eqref{eq:intro-splitting} \cite[Open Question~1, p.~217]{Koi21}:
\begin{quote}
 ``{\emph{Is it possible to obtain \(W^{2,\,\infty}(\Omega)\) estimates with no extra
 assumption \((2.11)\) on \(a_{ij}\)?}}''\footnote{Assumption \((2.11)\) in
 \cite{Koi21} is precisely the condition in \eqref{eq:intro-splitting}.}
\end{quote}
In the flattened coordinates, \eqref{eq:intro-splitting} requires
the normal to be an eigenvector of \(A\) at every point of the flat
boundary. Removing this restriction would extend the boundary estimate
to general uniformly elliptic operators in nondivergence form,
without any further condition on the mixed coefficients \(a_{in}\).

In this paper we remove \eqref{eq:intro-splitting} while retaining
the hypotheses on the coefficients of \eqref{eq:intro-L},
the right hand side and the two obstacles in
\cite[(1.2), (1.4), (1.5) and (2.1)]{Koi21}.
For the penalty \(\beta\in C^2(\mathbb R)\) we retain
\textup{(i)} and \textup{(iii)} of \cite[(2.2)]{Koi21}, but do not
require the linear growth in \textup{(ii)}.
Koike \cite[p.~206]{Koi21} assumes that \(\partial\Omega\) is smooth,
whereas \(C^4\) regularity suffices here. We collect the hypotheses for our estimate below.
\begin{enumerate}[label=(A\arabic*),leftmargin=3em]
\item\label{ass:domain}
The set \(\Omega\subset\mathbb R^n\), with \(n\ge1\), is a bounded domain
whose boundary is of class \(C^4\).
\item\label{ass:coeff}
The matrix \(A=(a_{ij})\) is symmetric and
\(a_{ij},b_i,f,c,\varphi,\psi\in C^2(\overline\Omega)\).
We assume that \(c\geq0\) and that \(A\) is uniformly positive
definite. Thus, for some \(\theta>0\), we have
\begin{equation}\label{eq:ellipticity}
 \theta|\xi|^2\leq\langle A(x)\xi,\xi\rangle\leq\Theta|\xi|^2
 \qquad\text{for }x\in\overline\Omega,\ \xi\in\mathbb R^n,
\end{equation}
where the upper bounds \(\Theta\) for the eigenvalues of \(A\) and
\(M_c\) for \(c\) follow from continuity on \(\overline\Omega\).
\item\label{ass:obstacles}
The two obstacles satisfy the compatibility condition
\begin{equation}\label{eq:compatibility}
 \varphi\leq\psi\quad\text{in }\Omega
 \qquad\text{and}\qquad
 \varphi\leq0\leq\psi\quad\text{on }\partial\Omega.
\end{equation}
\item\label{ass:beta}
The penalty \(\beta\in C^2(\mathbb R)\) satisfies
\begin{equation}\label{eq:beta-assumptions}
 \beta(t)=0\quad\text{for }t\leq0
 \qquad\text{and}\qquad
 \beta'(t)\geq0,\quad\beta''(t)\geq0\quad\text{in }\mathbb R.
\end{equation}
As in \eqref{eq:intro-penalty}, we put
\(\beta_\varepsilon(t)=\beta(t/\varepsilon)\) for \(0<\varepsilon<1\).
\end{enumerate}

Our main result gives \eqref{eq:intro-target} under
\ref{ass:domain}--\ref{ass:beta}, with one and the same bound for
all the functions \(\beta\) satisfying \eqref{eq:beta-assumptions}.

\begin{theorem}[Uniform global second derivative estimate]\label{thm:global}
Under the assumptions \ref{ass:domain}, \ref{ass:coeff},
\ref{ass:obstacles} and \ref{ass:beta}, let \(0<\varepsilon<1\) and let
\(u^\varepsilon\in W^{2,p}(\Omega)\cap W^{1,p}_0(\Omega)\) with \(n<p<\infty\) be a
strong solution of
\begin{equation}\label{eq:main-problem}
 \begin{cases}
 -a_{ij}u^\varepsilon_{ij}+b_{i} u^\varepsilon_{i}+cu^\varepsilon
 +\beta_\varepsilon(u^\varepsilon-\psi)
 -\beta_\varepsilon(\varphi-u^\varepsilon)=f
       &\text{in }\Omega,\\
 u^\varepsilon=0&\text{on }\partial\Omega.
 \end{cases}
\end{equation}
Then $u^\varepsilon\in W^{2,\infty}(\Omega)$ and satisfies
\begin{equation}\label{eq:global-estimate}
 \|u^\varepsilon\|_{W^{2,\,\infty}(\Omega)}\le C,
\end{equation}
where \(C\) depends only on \(n,\theta,\,\Theta\), the domain, and the \(C^2\)
norms of the coefficients and data. The dependence on the domain is through
its diameter and a fixed finite collection of $C^4$ boundary coordinate maps,
their inverses, and their sizes. The constant is independent of both
\(\varepsilon\) and the function $\beta$ satisfying \ref{ass:beta}, and no
condition of the form \eqref{eq:intro-splitting} is required.
\end{theorem}

\begin{remark}\label{rem:scope}
Theorem~\ref{thm:global} should be read as a boundary regularity
result for the penalized bilateral problem, going beyond the
a priori estimate for a fixed penalty. The uniform \(W^{2,\infty}\)
bound is independent of both \(\varepsilon\) and the penalty
profile \(\beta\), and therefore yields a uniform \(C^{1,1}\)
bound for the penalized solutions up to the fixed boundary.
This is precisely what is needed to pass to the limit and obtain
\(C^{1,1}\) regularity for the solution of the bilateral obstacle
problem. Indeed, for a fixed \(\beta\not\equiv0\), the convergence
of \(u^\varepsilon\) in \(C^1(\overline\Omega)\) as
\(\varepsilon\to0\) allows us to pass to the limit in the
Lipschitz estimate for \(Du^\varepsilon\).

Moreover, removing \eqref{eq:intro-splitting} eliminates the
structural restriction on the mixed coefficients used in Koike's
boundary Bernstein argument \cite[Theorem~2.6]{Koi21}, while
retaining only \(C^2\) regularity of the coefficients and data.
Indeed, differentiating \(u_{in}^2\) in the normal direction
brings in \(u_{inn}\), for \(i<n\). In the absence of
\eqref{eq:intro-splitting}, tangential differentiation of the
boundary equation no longer determines \(u_{inn}\) in terms
of derivatives of order at most two. The change of coordinates
in \cite[Proposition~2.8]{Koi21} is given for
\(A\in C^{3,\alpha}\). We retain the mixed terms in the
boundary equation and use them in choosing the direction of
differentiation. Since every bounded smooth domain satisfies
\ref{ass:domain}, this gives an affirmative answer to
\cite[Open Question~1, p.~217]{Koi21}.
\end{remark}

\begin{remark}\label{rem:growth}
We do not require the linear growth of \(\beta\) at \(+\infty\)
in \cite[(2.2)(ii)]{Koi21}. For example, \eqref{eq:global-estimate}
holds for \(\beta(t)=(\max\{t,0\})^3\). The constant is unchanged
even if we take \(\beta_\varepsilon(t)
=\beta^{(\varepsilon)}(t/\varepsilon)\), where the functions
\(\beta^{(\varepsilon)}\) satisfy \ref{ass:beta} and may vary with
\(\varepsilon\).

For convergence one has to be more careful, since for
\(\beta\equiv0\) both obstacles disappear from the equation.
For any fixed nonzero \(\beta\) satisfying \ref{ass:beta},
convexity implies that \(\beta(t)\to+\infty\) as \(t\to+\infty\).
The bounds on the two penalties then give
\[
 \varphi-\varepsilon T\leq u^\varepsilon\leq\psi+\varepsilon T
 \qquad\text{in }\Omega,
\]
where \(T\) may depend on \(\beta\). In fact, comparison gives
\(|u^\varepsilon-u|\leq\varepsilon T\) for the unique
strong solution \(u\) of the bilateral problem. It follows from
the uniform \(W^{2,q}\) estimates that \(u^\varepsilon\to u\)
in \(C^1(\overline\Omega)\) and \(u^\varepsilon\rightharpoonup u\)
in \(W^{2,q}(\Omega)\) for every \(1<q<\infty\) as
\(\varepsilon\to0\).
\end{remark}

\begin{remark}\label{rem:boundary-regularity}
After flattening the boundary by the change of variables
\(y=\boldsymbol\Phi(x),\ y_k=\Phi^k(x)\), the coefficient of \(\partial_{y_k}\)
contains \(-a_{ij}\partial_{ij}\Phi^k\) (see \eqref{eq:transformed-b}).
Two differentiations of this term require four derivatives of
the chart, but only two of \(a_{ij}\). This accounts for the
\(C^4\) regularity of \(\partial\Omega\) in \ref{ass:domain}.
\end{remark}

It is worth pointing out that even a global \(C^{1,1}\) estimate
for the solution of the variational inequality would not suffice
for our purpose. Indeed, although the penalized solutions converge
in \(C^1(\overline\Omega)\) for a fixed nonzero penalty, this
convergence alone gives no information on the size of their
second derivatives.

\subsection{Strategy of the proof and organization}

We first explain the choice of the auxiliary function near the
boundary. Let \(u=u^\varepsilon\) be smooth and suppose that,
after flattening the boundary, the domain lies locally in
\(\{x_n>0\}\). Since \(u=0\) on \(\{x_n=0\}\), the first and second
tangential derivatives of \(u\) vanish there. Both penalties
also vanish by \eqref{eq:compatibility}. The mixed derivatives
\(u_{in}\), \(i<n\), however, still occur in the boundary
equation. In this paper, one of the main novelty is that we retain the mixed term and replace
\(u_{nn}^2\) in \(|D^2u|^2\) by \(z^2\), where
\begin{equation}\label{eq:intro-boundary-equation}
 z \coloneqq u_{nn} + 2\sum_{i=1}^{n-1} \frac{a_{in}}{a_{nn}}u_{in}
             - \frac{b_n}{a_{nn}}u_n + \frac{f}{a_{nn}} .
\end{equation}
Thus \(z\) vanishes on the flat boundary by
\eqref{eq:main-problem}, and in the whole coordinate patch
we consider the nonnegative function
\begin{equation}\label{eq:intro-Q}
 \mathcal{Q}=\sum_{(i,j)\ne(n,\,n)}u_{ij}^2+z^2.
\end{equation}
Once \(Du\) is bounded, an estimate for \(\mathcal Q\)
gives one for \(D^2u\), since \(u_{nn}\) can be recovered
from \eqref{eq:intro-boundary-equation}. To estimate
\(\mathcal Q\) at the boundary, we take the oblique derivative
determined by the mixed term in \(z\) and choose the cutoff
\(\eta\) accordingly. More precisely, we set
\begin{equation}\label{eq:intro-oblique-cutoff}
 \mathcal N = \partial_n+2\sum_{i=1}^{n-1}\frac{a_{in}}{a_{nn}}\partial_i
 \qquad\text{and}\qquad
 \mathcal N\eta=0\quad\text{on }\{x_n=0\} .
\end{equation}

\emph{The key observation is that the third derivatives cancel
exactly in \(\mathcal N\mathcal Q\) on the flat boundary.}
Since \(z\) and all the purely tangential second derivatives
vanish there, only the mixed derivatives contribute when we
differentiate \eqref{eq:intro-Q} and then set \(x_n=0\).
Now \(z=0\) reads \(\mathcal N u_n=(b_nu_n-f)/a_{nn}\).
Differentiating this identity in \(x_i\), \(i<n\), we can
eliminate \(u_{inn}\) from \(\mathcal N u_{in}\). The terms
in \(u_{ijn}\) so obtained cancel those in the tangential
part of \(\mathcal N u_{in}\), leaving only derivatives of
\(u\) of order at most two. It is this cancellation that
allows us to dispense with \eqref{eq:intro-splitting}.

For the weight \(\rho=e^{Kx_n}\eta^2\), the choice of \(\eta\)
gives \(\mathcal N\rho=K\rho\) on the flat boundary. Taking
\(K\) sufficiently large, we can absorb the quadratic terms in
\(\rho\mathcal N\mathcal Q\) into \(K\rho\mathcal Q\). As in
\cite[Proposition~2.4 and Theorem~2.6]{Koi21}, we add a multiple
of the sum of the two penalties and \(|Du|^2\) to \(\rho\mathcal Q\)
and denote the resulting function by \(W\). If \(W\) attains its
maximum on the flat boundary, its tangential derivatives vanish
there and hence \(\mathcal N W=\partial_n W\leq0\). At an interior
maximum we use the convexity and monotonicity of the penalty to
estimate \(W\) without any uniform upper bound on the first or
second derivative of the penalty.

The remainder of the paper is organized as follows.
In Section~\ref{sec:setting} we collect the preliminary estimates
and discuss the smooth problems to be used in the approximation.
Section~\ref{sec:adapted} is devoted to the differential inequalities
for \(\mathcal{Q}\) which are needed in the proof of Proposition~\ref{prop:local}
in Section~\ref{sec:boundary}. Finally, in Section~\ref{sec:global-proof}
we combine the boundary and interior estimates and pass to the limit
in the smooth problems to prove Theorem~\ref{thm:global}.

\section{Uniform preliminary estimates}\label{sec:setting}

In this section we first estimate the two functions
\(\beta_\varepsilon(u^\varepsilon-\psi)\) and
\(\beta_\varepsilon(\varphi-u^\varepsilon)\) separately. Once this
is done, the \(W^{2,q}\) estimates for linear equations apply to
\eqref{eq:main-problem}. We use them both in passing to the limit
as \(\varepsilon\to0\) and in solving the smooth problems for
fixed \(\varepsilon\).

\subsection{Uniform lower-order estimates}

We write \(u = u^\varepsilon\) in the following lemma and begin by comparing
\(u\) with \(\psi + t\) and \(\varphi - t\) for \(t > 0\). Since the first
and second derivatives are unchanged by the addition of a constant,
it is convenient to use the operator
\begin{equation}\label{eq:L0-low-order}
 L_{0} v = - a_{ij}v_{ij} + b_iv_{i}.
\end{equation}
Repeated Latin indices are summed from \(1\) to \(n\), except
for the fixed index \(n\). For derivatives of \(a_{ij}\) and \(b_i\)
we follow \cite[p.~212]{Koi21} and write
\(a_{ij, k} = \partial_k a_{ij}\) and \(b_{i, k} = \partial_k b_i\).
With the Euclidean norm for arrays of derivatives we have
\[
 |D^2u|^2 = \sum_{i = 1}^n u_{ii}^2 + 2\sum_{1 \leq i < j \leq n}u_{ij}^2
\]
and
\begin{equation}\label{eq:D3-norm}
 \left\lvert D^3u \right\rvert^{2} = \sum_{i, \,j, k = 1}^{n} u_{ijk}^2
  =\sum_{k = 1}^n\left| \partial_kD^2u \right|^{2}.
\end{equation}

\begin{lemma}[Uniform lower-order estimates]\label{lem:lower-order}
Under the hypotheses of Theorem \ref{thm:global}, there is a constant \(C_{0}\)
independent of \(\varepsilon\) and of the penalty function such that
\begin{equation}\label{eq:lower-order}
 \lVert u \rVert_{L^\infty(\Omega)}
 +\lVert Du \rVert_{L^\infty(\Omega)}
 +\lVert \beta_\varepsilon(u - \psi) \rVert_{L^\infty(\Omega)}
 +\bigl\lVert \beta_\varepsilon(\varphi - u) \bigr\rVert_{L^\infty(\Omega)}
  \leq C_{0}.
\end{equation}
Moreover, for every \(1 < q < \infty\), there is a constant \(C_{q}\) with
the same independence such that
\begin{equation}\label{eq:W2q}
\lVert u \rVert_{W^{2, q}(\Omega)} \leq C_q.
\end{equation}
\end{lemma}

\begin{proof}
The zero trace of \(u\) gives \(u=0\) at every boundary point,
since \(W^{2,p}(\Omega)\) embeds into \(C^{1,\alpha}(\overline\Omega)\)
for some \(\alpha>0\). Fix \(t>0\). On \(\partial\Omega\) we have
\[
 u-\psi-t=-\psi-t\leq-t
 \qquad\text{and}\qquad
 \varphi-u-t=\varphi-t\leq-t
\]
by \eqref{eq:compatibility}. Thus neither of the open sets
\(\{u-\psi>t\}\) and \(\{\varphi-u>t\}\) meets a sufficiently
small neighbourhood of \(\partial\Omega\).
On each such set we can use the maximum principle in the form
given in \cite[Theorem~9.1]{GT01}. More precisely, let
\(G\Subset\Omega\), i.e., \(G\) is open and \(\overline G\) is
a compact subset of \(\Omega\). For \(v\in W^{2,p}(G)\cap C(\overline G)\)
with \(v=0\) on \(\partial G\), writing \(t^+=\max\{t,0\}\), we have
\begin{equation}\label{eq:strict-maximum-principle}
 \sup_G v \leq C\lVert (L_{0} v)^ + \rVert_{L^{n}(G)}.
\end{equation}
	
	\emph{Step 1. Bounds for the penalty terms.}
Throughout the paper \(\|\cdot\|_\infty\) denotes the \(L^\infty\)
norm on the domain in question. We put
\[
 r = u - \psi \qquad\text{and}\qquad s = \varphi - u .
\]
Since \(r + s = \varphi - \psi \leq 0\) and the penalty vanishes on the
negative half-line, we have
\begin{equation*}
 \beta_\varepsilon(r)\beta_\varepsilon(s) = 0.
\end{equation*}
For the comparison with the upper obstacle we put
\begin{align*}
 M_+&=\left\lVert (f - L\psi)^ + \right\rVert_\infty,
\end{align*}
and for the comparison with the lower obstacle we put
\begin{align*}
 M_-&=\left\lVert (L\varphi - f)^ + \right\rVert_\infty .
\end{align*}
If \(\beta_\varepsilon(r(x)) > M_+\) at some point \(x\), continuity
allows us to choose \(0 < t < r(x)\) in such a way that
\(\beta_\varepsilon(t) > M_+\).
Since $r \leq 0$ on the boundary, it follows by continuity that
the set \(\{r > t\}\) has compact closure in \(\Omega\). Moreover, as \(s < 0\) on this set, the lower
penalty vanishes there, and by monotonicity of the upper penalty
we obtain
	\begin{align*}
L_0(r - t)&=f - L\psi - cr - \beta_\varepsilon(r)\\
 &\leq f - L\psi - ct - \beta_\varepsilon(t)\\
 &\leq M_+ - \beta_\varepsilon(t) < 0.
	\end{align*}
	This contradicts \eqref{eq:strict-maximum-principle}, since \(r - t\)
is positive in $\{u - \psi > t\}$ and vanishes on its boundary.

If the lower penalty satisfies \(\beta_\eps(s(x)) > M_-\) at some
point \(x\), we may likewise choose $0 < t < s(x)$ so that
\(\beta_\varepsilon(t) > M_-\). As \(r < 0\)
on \(\{s > t\}\), the same calculation gives
	\[\begin{aligned}
L_{0}(s - t)&=L\varphi - f - cs - \beta_\varepsilon(s)\\
 &\leq L\varphi - f - ct - \beta_\varepsilon(t)\\
  &\leq M_- - \beta_\varepsilon(t) < 0.
	\end{aligned}\]
	Since \(\varphi - u \leq 0\) on $\partial\Om$, the maximum principle
	on $\{\varphi - u > t\}$ yields the same contradiction, from which it
 	follows that
\begin{align}
\label{eq:upper-penalty-bound}0 \leq \beta_\varepsilon(u - \psi)&\leq\bigl\lVert (f - L\psi)^ + \bigr\rVert_\infty,
\end{align}
and
\begin{align}
\label{eq:lower-penalty-bound}0 \leq \beta_\varepsilon(\varphi - u)&\leq\left\lVert (L\varphi - f)^ + \right\rVert_\infty.
\end{align}
	
	\emph{Step 2. A bound for the solution.}
We write \(B_R(y)\) for the open ball of radius \(R\) centred
at \(y\) in \(\mathbb R^n\) and \(B_R=B_R(0)\).
After a translation, choose \(R_0>0\) such that
\(\overline\Omega\subset B_{R_0}\), and define
	\begin{equation*}
 \gamma = 1 + \frac{\|b\|_{L^\infty(\Omega)}}{\theta}
\end{equation*}
and
\begin{equation}\label{eq:barrier-parameters}
 w(x) = \frac{e^{2\gamma R_{0}} - e^{\gamma(x_1 + R_{0})}}{\theta\gamma}.
\end{equation}
Since the barrier depends only on \(x_1\), its only nonzero
derivatives of the first and second orders are
\[
 w_{1} = - \theta^{-1}e^{\gamma(x_{1} + R_{0})} \qquad \text{and} \qquad  w_{11} = \gamma w_{1}.
\]
It follows that
	\begin{align}
 		L_0 w
 		=\frac{e^{\gamma(x_1 + R_{0})}}{\theta}
 		\bigl(a_{11}\gamma - b_1\bigr)
		\geq\frac{e^{\gamma(x_{1} + R_{0})}}{\theta}
		\bigl(\theta\gamma - \lvert b_1 \rvert\bigr)
		\geq1.
		\label{eq:barrier-L0}
 	\end{align}
	Fix $\delta > 0$ and set
	\[
		G = \left\{u - \| \varphi \|_{L^\infty(\Omega)}
		-\bigl(\norm f_{L^\infty(\Omega)} + \delta\bigr)w > 0\right\}.
	\]
	If \(G\) is nonempty, then \(G\Subset\Omega\), since \(u = 0\)
    on \(\partial\Omega\) and \(w\) has a positive minimum there.
    In \(G\) we have \(u > 0\) and \(u > \varphi\), so the lower
    penalty vanishes and the equation yields
	\begin{equation*}
 		L_{0} u = f - cu - \beta_\varepsilon(u - \psi)
 		\leq\norm f_{L^\infty(\Omega)}.
	\end{equation*}
	By \eqref{eq:barrier-L0} we may therefore estimate the
    difference defining \(G\), for which we have
    \begin{equation*}
 		L_{0}\!\left[u - \left\lVert\varphi\right\rVert_{L^\infty(\Omega)}
		-\bigl(\left\lVert f\right\rVert_{L^\infty(\Omega)} + \delta\bigr)w\right]
		\leq - \delta < 0.
	\end{equation*}
 	The right-hand side of \eqref{eq:strict-maximum-principle}
    is thus zero for the function in brackets, which vanishes on
    \(\partial G\) and is positive in \(G\). It follows that \(G\)
    is empty, and on letting \(\delta\) tend to zero we obtain
    \begin{equation}\label{eq:u-upper}
		u \leq \left\lVert\varphi\right\rVert_{L^\infty(\Omega)}
 		+\left\lVert f\right\rVert_{L^\infty(\Omega)}\,\,w
 		\quad\text{inside }\Omega.
	\end{equation}

For the lower bound we apply the same argument to \(v = - u\),
whose lower and upper obstacles are now \( - \psi\) and \( - \varphi\),
respectively. Indeed, multiplying \eqref{eq:main-problem} by
\( - 1\), we obtain
\begin{equation*}
 L_0v + cv + \beta_\varepsilon(v + \varphi) - \beta_\varepsilon(-\psi - v) = - f .
\end{equation*}
On the open set where
\(v > \|\psi\|_\infty + (\|f\|_\infty + \delta)w\)
we have both \(v > 0\) and \(v > - \psi\), so that the second penalty
vanishes. Consequently, almost everywhere
on this set the equation gives
\[
 L_0v = - f - cv - \beta_\varepsilon(v + \varphi) \leq \bigl\lVert f\bigr\rVert_\infty,
\]
and by \eqref{eq:barrier-L0} we obtain
\[
\begin{aligned}
 L_0\big[v - \bigl\lVert\psi\bigr\rVert_\infty
 -\bigl(\bigl\lVert f\bigr\rVert_\infty + \delta\bigr)w\big]
 &\leq\bigl\lVert f\bigr\rVert_\infty
 -\bigl(\bigl\lVert f\bigr\rVert_\infty + \delta\bigr)L_0w \leq - \delta .
\end{aligned}
\]
Since \eqref{eq:strict-maximum-principle} again shows that the open
set must be empty, we may let \(\delta\) tend to zero to obtain
 	\begin{equation}\label{eq:u-lower}
 		-u \leq \left\lVert\psi\right\rVert_{L^\infty(\Omega)}
		+\left\lVert f\right\rVert_{L^\infty(\Omega)}\,w
 		\quad\text{inside }\Omega.
	\end{equation}
	Combining \eqref{eq:u-upper} and \eqref{eq:u-lower} with
\eqref{eq:barrier-parameters}, we obtain
\begin{equation}\label{eq:u-Linfty}
 \|u\|_{L^\infty(\Omega)}
 \leq\max\bigl\{\|\varphi\|_\infty, \|\psi\|_\infty\bigr\}
    +\frac{e^{2\gamma R_{0}}}{\theta\gamma}\|f\|_\infty \leq C .
\end{equation}

\emph{Step 3. Derivative estimates.}
To apply the linear Dirichlet estimates with the bounds
obtained in Step~1, we write \eqref{eq:main-problem} in the form
\begin{equation}\label{eq:linear-equation-bounded-rhs}
 -a_{ij}u_{ij} + b_i u_i + cu
 =f - \beta_\varepsilon(u - \psi) + \beta_\varepsilon(\varphi - u).
\end{equation}
Since \(|A|^2 = \operatorname{Tr}(A^2) \leq n\Theta^2\), by the
Cauchy--Schwarz inequality we have
\begin{align*}
 M_+&=\|(f - L\psi)^ + \|_\infty\\
 &\leq \|f\|_\infty + \sqrt{n}\Theta\|D^2\psi\|_\infty+
      \|b\|_\infty\|D\psi\|_\infty + \|c\|_\infty\|\psi\|_\infty
\end{align*}
and
\begin{align*}
 M_-&=\|(L\varphi - f)^ + \|_\infty\\
 &\leq \|f\|_\infty + \sqrt{n}\Theta\|D^2\varphi\|_\infty+
      \|b\|_\infty\|D\varphi\|_\infty + \|c\|_\infty\|\varphi\|_\infty .
\end{align*}
If \(g\) denotes the right-hand side of \eqref{eq:linear-equation-bounded-rhs}
and \(|\Omega|\) is the Lebesgue measure of \(\Omega\), the fact
that the two penalties cannot be positive at the same point
gives, for every \(1 < q < \infty\), the estimate
\begin{align*}
 \left\| g - f \right\|_{L^q(\Omega)}^{q}
&=\int_{\{r > 0\}}\beta_\varepsilon(r)^{q}\,dx + \int_{\{s > 0\}}\beta_\eps(s)^{q}\,dx\\
 &\leq \max(M_+, \,M_-)^{q}|\Omega| .
\end{align*}
When \(1 < q \leq p\) the global Dirichlet estimate applies directly,
whereas for \(q > p\) we first solve \(Lv = g\) with zero trace in
$W^{2, q}$. Since
\(v - u \in W^{2, \,p}\cap W_{0}^{1, \,p}\) and \(L(v - u) = 0\), uniqueness for the
linear Dirichlet problem in this space gives \(v = u\) \cite[Theorems~9.13 and~9.15]{GT01}. In either case we obtain
 	\begin{align}
 		\norm u_{W^{2, q}(\Omega)}
		&\leq C_{q}\bigl(\norm f_{L^q(\Om)}
		+\norm{\beta_\varepsilon(u - \psi)}_{L^{q}(\Omega)}\notag\\
		&\hspace{4em}
 		+\left\lVert \beta_\varepsilon(\varphi - u) \right\rVert_{L^{q}(\Omega)}
		+\norm u_{L^{q}(\Omega)}\bigr)
 		\leq C_{q}.
		\label{eq:global-W2q-calculation}
 	\end{align}
For \(0<\alpha<1\) we write the H\"older seminorm of \(g\)
on \(\overline\Omega\) as
\[
 [g]_\alpha=[g]_{C^{0,\alpha}(\overline\Omega)}
 =\sup_{\substack{x,y\in\overline\Omega\\ x\ne y}}
       \frac{|g(x)-g(y)|}{|x-y|^\alpha}.
\]
Taking \(q = 2n\) in \eqref{eq:global-W2q-calculation} and
applying Morrey's inequality with exponent \(1-n/q=1/2\), we obtain
\begin{equation}\label{eq:gradient-bound}
\begin{aligned}
 \left\| Du \right\|_{L^\infty}+[Du]_{C^{0, 1/2}}
 &\leq C\norm{Du}_{W^{1, 2n}(\Omega)}\\
 &\leq C\bigl\lVert u \bigr\rVert_{W^{2, \,2n}(\Omega)} \leq C.
\end{aligned}
\end{equation}
	The choice $q = 2n$ gives the gradient bound in \eqref{eq:lower-order},
while \eqref{eq:global-W2q-calculation} gives \eqref{eq:W2q} for every
\(1 < q < \infty\). In both estimates the penalties enter only through the
bounds \(M_+\) and \(M_-\), which depend on the data alone.
\end{proof}

Although the preceding estimates hold for every penalty, the
convergence mentioned after \eqref{eq:intro-penalty} depends on
the choice of the penalty. Indeed, provided that \(\beta\) is
fixed and is not identically zero, we can find \(s_0 > 0\) such
that \(\beta(s_0) > 0\). By convexity and
the fact that \(\beta(0) = 0\), we have
\[
 \beta(t) \geq \frac{t}{s_0}\beta(s_0)\qquad(t \geq s_0).
\]
We may therefore choose \(T\) with \(\beta(T) > \max(M_+, M_-)\), where \(M_+\) and \(M_-\) are as in the proof of Lemma~\ref{lem:lower-order}.
It follows from \eqref{eq:upper-penalty-bound} and
\eqref{eq:lower-penalty-bound} that
\[
 \varphi - \varepsilon T \leq u^\varepsilon \leq \psi + \varepsilon T
       \qquad\text{in }\Omega.
\]
Given any sequence of \(\varepsilon\)'s tending to zero, we fix
\(q > n\) and apply \eqref{eq:W2q}. By the compact Sobolev embedding
and weak compactness, we may pass to a subsequence along which
\[
 u^\varepsilon \longrightarrow u\quad\text{in }C^1(\overline\Omega)\quad\text{as }\varepsilon \rightarrow 0
\]
and
\[
 u^\varepsilon \rightharpoonup u\quad\text{in }W^{2, q}(\Omega)\quad\text{as }\varepsilon \rightarrow 0.
\]
The uniform convergence implies that \(\varphi \leq u \leq \psi\)
in \(\Omega\) and that \(u = 0\) on \(\partial\Omega\).
In order to determine the sign of \(Lu - f\) in the open set
where \(u < \psi\), let \(0 \leq \zeta \in C_c^\infty(\{u < \psi\})\).
Since the support of \(\zeta\) is a compact subset of \(\{u < \psi\}\),
we have \(u^\varepsilon < \psi\) on this support for all sufficiently
small \(\varepsilon\). The upper penalty thus vanishes there, and
by the weak convergence in \(W^{2, q}(\Omega)\) we obtain
\[
 \int_\Omega (Lu - f)\zeta\,dx
   =\lim_{\varepsilon \rightarrow 0}
     \int_\Omega\beta_\varepsilon(\varphi - u^\varepsilon)\zeta\,dx
   \geq0.
\]
Similarly, for \(0 \leq \zeta \in C_c^\infty(\{u > \varphi\})\),
the lower penalty vanishes on the support of the test function
for all sufficiently small \(\varepsilon\), whence we obtain
\[
 \int_\Omega (Lu - f)\zeta\,dx
   = - \lim_{\varepsilon \rightarrow 0}
     \int_\Omega\beta_\varepsilon(u^\varepsilon - \psi)\zeta\,dx
   \leq0.
\]
Since the test functions are arbitrary, \(u\) satisfies both
inequalities following \eqref{eq:intro-L} almost everywhere in the
respective open sets. For any strong solution \(v\in W^{2,q}(\Omega)\)
of the bilateral problem with zero boundary values, we claim that
\begin{equation*}
 \left\lVert u^\varepsilon - v\right\rVert_{L^\infty(\Omega)}
 \leq\varepsilon T.
\end{equation*}
Indeed, let \(G = \{u^\varepsilon - v > \varepsilon T\}\), which is
compactly contained in \(\Omega\) since both functions vanish on
\(\partial\Omega\). By the choice of \(T\), at each point of \(G\)
we have
\[
 \varphi \leq v < u^\varepsilon - \varepsilon T \leq \psi ,
\]
so that \(\beta_\varepsilon(\varphi - u^\varepsilon) = 0\) and \(Lv \geq f\)
almost everywhere in \(G\). It follows that
\begin{align*}
 L_0(u^\varepsilon - v - \varepsilon T)
 &= f - Lv - \beta_\varepsilon(u^\varepsilon - \psi) - c(u^\varepsilon - v)\\
 &\leq f - Lv \leq 0\qquad\text{a.e. in }G .
\end{align*}
Applying \eqref{eq:strict-maximum-principle} to
\(u^\varepsilon - v - \varepsilon T\), which vanishes on \(\partial G\),
we conclude that the open set \(G\) must be empty. In the same way, on the set
\(\{v - u^\varepsilon > \varepsilon T\}\) we have
\[
 \varphi \leq u^\varepsilon + \varepsilon T < v \leq \psi ,
\]
whence \(\beta_\varepsilon(u^\varepsilon - \psi) = 0\) and \(Lv \leq f\)
almost everywhere there. Since on this set we have
\begin{align*}
 L_0(v - u^\varepsilon - \varepsilon T)
 &= Lv - f - \beta_\varepsilon(\varphi - u^\varepsilon) - c(v - u^\varepsilon)\\
 &\leq Lv - f \leq 0 ,
\end{align*}
another application of \eqref{eq:strict-maximum-principle} gives
\(v - u^\varepsilon \leq \varepsilon T\) and proves the claim. Letting \(\varepsilon\to0\) along the subsequence for which
\(u^\varepsilon\to u\) in \(C^1(\overline\Omega)\), we obtain
\(v=u\), which proves uniqueness. In particular,
\[
 \|u^\varepsilon-u\|_\infty\leq\varepsilon T
 \qquad\text{for every }0<\varepsilon<1.
\]
The same estimate identifies the limit of any subsequence
converging in \(C^1(\overline\Omega)\) or weakly in
\(W^{2,q}(\Omega)\). Taking \(q=2n\) in \eqref{eq:W2q} and using
the compact embedding into \(C^1(\overline\Omega)\), we thus have
\[
 u^\varepsilon\longrightarrow u\quad\text{in }C^1(\overline\Omega)
 \qquad\text{as }\varepsilon\to0,
\]
and weak compactness in \eqref{eq:W2q} gives, for each \(1<q<\infty\),
\[
 u^\varepsilon\rightharpoonup u\quad\text{in }W^{2,q}(\Omega)
 \qquad\text{as }\varepsilon\to0 .
\]

If the penalty varies with \(\varepsilon\), as in
Remark~\ref{rem:growth}, the number \(T\) may no longer be
chosen independently of \(\varepsilon\). Fix \(\delta>0\)
and suppose that
\[
 \beta^{(\varepsilon)}(\delta/\varepsilon)>\max\{M_+,M_-\}.
\]
In view of \eqref{eq:upper-penalty-bound} and
\eqref{eq:lower-penalty-bound}, we then have
\[
 \beta^{(\varepsilon)}\left(\frac{u^\varepsilon-\psi}{\varepsilon}\right)
 \leq M_+<\beta^{(\varepsilon)}(\delta/\varepsilon)
\]
and
\[
 \beta^{(\varepsilon)}\left(\frac{\varphi-u^\varepsilon}{\varepsilon}\right)
 \leq M_-<\beta^{(\varepsilon)}(\delta/\varepsilon).
\]
Monotonicity gives \(\varphi-\delta<u^\varepsilon<\psi+\delta\).
Consequently, on \(\{u^\varepsilon-u>\delta\}\) we have
\(u<\psi\) and \(u^\varepsilon>\varphi\), whereas on
\(\{u-u^\varepsilon>\delta\}\) we have \(u>\varphi\) and
\(u^\varepsilon<\psi\). Applying \eqref{eq:strict-maximum-principle}
on these two sets as above, we obtain
\[
 \|u^\varepsilon-u\|_\infty\leq\delta .
\]
Thus, if \(\beta^{(\varepsilon)}(\delta/\varepsilon)\to+\infty\)
as \(\varepsilon\to0\) for each \(\delta>0\), the last bound
holds for all sufficiently small \(\varepsilon\), with the
threshold depending on \(\delta\). It follows as before from
\eqref{eq:W2q} that \(u^\varepsilon\to u\) in
\(C^1(\overline\Omega)\) as \(\varepsilon\to0\).

Returning to the notation \(u = u^\varepsilon\), we first consider
the case \(n = 1\), in which \eqref{eq:main-problem} gives
\begin{equation*}
 a_{11}u'' = b_1u' + cu + \beta_\varepsilon(u - \psi) - \beta_\varepsilon(\varphi - u) - f,
\end{equation*}
and by \eqref{eq:lower-order} and the bounds for the two penalties we obtain
\begin{equation}\label{eq:one-dimensional-equation}
 \theta\left\lVert u'' \right\rVert_\infty
 \leq\left\| b_{1} \right\|_\infty\lVert u' \rVert_\infty + \norm c_\infty\norm u_\infty
    +\max(M_+, M_-) + \norm f_\infty \leq C.
\end{equation}
It remains to bound the second derivatives for \(n\geq2\).
The solvability argument in the next subsection also applies
when \(n=1\).

In the flattened coordinates we write \(x=(x',x_n)\), where
\(x'=(x_1,\ldots,x_{n-1})\). Greek indices refer to the tangential
directions and are summed from \(1\) to \(n-1\) when repeated. Denoting
by \(B'_R\) the ball of radius \(R > 0\) about the origin in
\(\mathbb R^{n - 1}\), we put
\begin{equation}\label{eq:flat-cylinder-notation}
 \mathcal C_R^+ = B'_R\times(0, R) \qquad \text{and} \qquad \Gamma_R = B'_R\times\{0\}.
\end{equation}
Only the base \(\Gamma_R\) corresponds to the boundary of \(\Omega\).
Thus \(u=0\) on \(\Gamma_R\), and no boundary data are needed on the
top or sides of the cylinder. With \(r=u-\psi\) and \(s=\varphi-u\)
as in the proof of Lemma~\ref{lem:lower-order}, we write, following
\cite[p.~210]{Koi21},
\begin{equation*}
 \overline{\beta_\varepsilon} = \beta_\varepsilon(r) \qquad \text{and} \qquad \underline{\beta_\varepsilon} = \beta_\varepsilon(s),
\end{equation*}
so that the equation to be differentiated takes the form
\[
 L_0u = f - cu - \overline{\beta_\varepsilon} + \underline{\beta_\varepsilon} .
\]
We keep \(C_0\) fixed in \eqref{eq:lower-order} and use \(C\) for constants
depending only on the data in Theorem~\ref{thm:global}, indicating
any further dependence by subscripts.

\subsection{Smooth approximate problems}

In the interior we shall differentiate the equation twice and
shall therefore need fourth derivatives of the solution. On the
boundary, however, we differentiate the boundary identity only
once in a tangential direction, so that it suffices to have
continuous third derivatives up to
\(\partial\Omega\). We need this regularity for each fixed
\(\varepsilon\), since the estimate in Theorem~\ref{thm:global}
involves no bounds on derivatives of order three or four.

\begin{lemma}[Smooth penalized problems]\label{lem:smooth-penalized-problem}
	Under \ref{ass:domain}, \ref{ass:coeff} and \ref{ass:obstacles},
 	with the coefficients and data smooth in some
	neighbourhood of $\overline\Omega$, let $\beta$ be a smooth penalty
	obeying \ref{ass:beta} which coincides with an affine function for
	every sufficiently large positive argument. Then, for any fixed \(0 < \varepsilon < 1\),
 	\eqref{eq:main-problem} admits a unique strong solution in
 	\(W^{2, \,p}(\Omega)\cap W^{1, p}_{0}(\Omega)\) for every $n<p<\infty$, and the solution
	belongs to
 	\begin{equation}\label{eq:smooth-solution-regularity}
 		C^4(\Omega)\cap C^{3}(\overline\Omega).
	\end{equation}
 	If the affine part has zero slope, then \(\beta\) vanishes identically
    by convexity and monotonicity.
\end{lemma}

\begin{proof}
With \(\varepsilon\) and \(p\) fixed, we observe that the two
penalties contribute with the same sign when we differentiate
with respect to the unknown. Indeed, we have
 	\begin{align}
		&\frac{d}{dt}\bigl(c(x)t + \beta_\varepsilon(t - \psi(x))
		-\beta_\varepsilon(\varphi(x) - t)\bigr)\notag\\
		={}&c(x) + \beta_\varepsilon'(t - \psi(x))
		+\beta_\eps'(\varphi(x) - t) \geq 0.
		\label{eq:G-star-monotone}
	\end{align}
Denoting the slope of the affine part by \(B\), we obtain by convexity
\begin{equation*}
 0 \leq \beta'(s) \leq B,
\end{equation*}
and
\begin{equation*}
 0 \leq \beta_\varepsilon'(s) = \varepsilon^{-1}\beta'(s/\varepsilon) \leq B/\varepsilon .
\end{equation*}
	
	For \(0 \leq \tau \leq 1\), consider the equations
	\begin{equation}\label{eq:continuation-problem}
		\begin{cases}
			L_0 v + (1 - \tau + \tau c)v
			+\tau\beta_\varepsilon(v - \psi) - \tau\beta_\varepsilon(\varphi - v)
			=\tau f&\text{in }\Om, \,\\
			v = 0&\text{on }\partial\Omega.
		\end{cases}
	\end{equation}
We call \(\tau\) admissible if \eqref{eq:continuation-problem}
has a strong solution. At \(\tau=0\) we can take \(v=0\).
For \(0\leq\tau\leq1\) the two penalty terms in
\eqref{eq:continuation-problem} are obtained by replacing
\(\beta\) in \eqref{eq:main-problem} by the function
\(t\mapsto\tau\beta(t)\). This function still vanishes for \(t\leq0\)
and has nonnegative first and second derivatives, as required
in \ref{ass:beta}. Moreover, \(1-\tau+\tau c\geq0\) and
\[
 \|1-\tau+\tau c\|_{C^2}\leq 1+\|c\|_{C^2}
 \qquad\text{and}\qquad
 \|\tau f\|_{C^2}\leq\|f\|_{C^2}.
\]
Since the constant in \eqref{eq:W2q} is independent of the
penalty function, taking \(q=p\) gives the uniform bound
\begin{equation}\label{eq:continuation-W2p}
 \|v\|_{W^{2, p}(\Omega)} \leq C_p\qquad(0 \leq \tau \leq 1).
\end{equation}
To prove that the set of admissible parameters is closed, suppose
that \(\tau_k \rightarrow \tau_\infty\) in \([0, 1]\) and let \(v_k\) be a
solution of \eqref{eq:continuation-problem} at \(\tau_k\). Since \(p > n\), we may apply weak compactness and
the compact Sobolev embedding to \eqref{eq:continuation-W2p} and
pass to a subsequence along which
    \[
 		v_{k} \rightharpoonup v_\infty
		\quad\text{in }W^{2, \,p}(\Omega), \quad\text{as }k \rightarrow \infty,
 	\]
and
 	\[
		v_{k} \longrightarrow v_\infty
		\quad\text{in }C^{1, \,\alpha}(\overline\Omega)
		\quad\text{for some }0 < \alpha < 1 - n/p, \quad\text{as }k \rightarrow \infty.
	\]
For fixed \(\varepsilon\), the bound on \(\beta_\varepsilon'\) gives
\begin{align*}
 &\|\tau_k\beta_\varepsilon(v_k-\psi)
       -\tau_\infty\beta_\varepsilon(v_\infty-\psi)\|_\infty\\
 \leq{}&\frac B\varepsilon\|v_k-v_\infty\|_\infty
       +|\tau_k-\tau_\infty|\,\|\beta_\varepsilon(v_\infty-\psi)\|_\infty
 \longrightarrow0 \qquad\text{as }k\rightarrow\infty .
\end{align*}
For the lower penalty the first term on the right is unchanged,
since \((\varphi-v_k)-(\varphi-v_\infty)=v_\infty-v_k\).
Replacing \(v_\infty-\psi\) by \(\varphi-v_\infty\) in the second term
therefore gives uniform convergence of the lower penalty as well.
For the second derivatives we use the
weak convergence of \((v_k)_{ij}\) in \(L^p(\Omega)\), since
\(a_{ij}\zeta \in L^{p/(p - 1)}(\Omega)\) whenever
\(\zeta \in L^{p/(p - 1)}(\Omega)\). Combining these facts with the
convergence in \(C^1(\overline\Omega)\), we find that \(v_\infty\)
solves \eqref{eq:continuation-problem} at \(\tau_\infty\), which
proves closedness.

For openness, let \(v\) solve \eqref{eq:continuation-problem}
at \(\tau\in[0,1]\). We endow
\(X=W^{2,p}(\Omega)\cap W^{1,p}_0(\Omega)\) with the \(W^{2,p}\)
norm. On moving \(\tau f\) to the left in
\eqref{eq:continuation-problem}, we obtain a map from
\(\mathbb R\times X\) to \(L^p(\Omega)\). To differentiate it
with respect to \(v\), take \(w=v-\psi\) or \(w=\varphi-v\).
For \(h\in X\), Taylor's formula gives
\begin{align*}
 &\beta_\varepsilon(w\pm h)-\beta_\varepsilon(w)
                        \mp\beta_\varepsilon'(w)h\\
 ={}&\frac{h^2}{\varepsilon^2}\int_0^1(1-t)
           \beta''\left(\frac{w\pm th}{\varepsilon}\right)\,dt .
\end{align*}
The upper sign applies to \(v-\psi\) and the lower one to
\(\varphi-v\). Since \(\beta''\) has compact support and
\(X\hookrightarrow C(\overline\Omega)\), the right hand side has
\(L^p\) norm at most \(C\varepsilon^{-2}\|\beta''\|_\infty\|h\|_X^2\).
Moreover, we have
\[
 \|\beta_\varepsilon'(w\pm h)-\beta_\varepsilon'(w)\|_\infty
 \leq\varepsilon^{-2}\|\beta''\|_\infty\|h\|_\infty
 \longrightarrow0\qquad\text{as }\|h\|_X\to0 .
\]
Thus the map is of class \(C^1\), and in view of
\eqref{eq:G-star-monotone} its derivative in the second variable is
\[
 h\longmapsto L_0h+\bigl(1-\tau+\tau c+
 \tau\beta_\varepsilon'(v-\psi)+
 \tau\beta_\varepsilon'(\varphi-v)\bigr)h.
\]
The coefficient of \(h\) lies between \(0\) and
\(1+\|c\|_\infty+2B/\varepsilon\), so this operator maps \(X\)
isomorphically onto \(L^p(\Omega)\) by
\cite[Theorems~9.13 and~9.15]{GT01}. The implicit function theorem
gives solvability for all parameters in a neighbourhood of
\(\tau\) in \([0,1]\). The set of admissible parameters is therefore
both open and closed in \([0,1]\) and contains \(0\), whence it
contains \(1\).

To prove uniqueness at \(\tau=1\), let \(v_1\) and \(v_2\) be two
solutions. For \(t>0\) the set \(\{v_1-v_2>t\}\) is compactly
contained in \(\Omega\). Subtracting the two equations and using
\eqref{eq:G-star-monotone}, we find on this set that
\begin{align*}
 L_0(v_1-v_2-t)
 &=-c(v_1-v_2)-\bigl(\beta_\varepsilon(v_1-\psi)
                    -\beta_\varepsilon(v_2-\psi)\bigr)\\
 &\quad+\beta_\varepsilon(\varphi-v_1)-\beta_\varepsilon(\varphi-v_2)
 \leq0.
\end{align*}
Since \(v_1-v_2-t\) vanishes on the boundary of this set,
\eqref{eq:strict-maximum-principle} gives \(v_1-v_2\leq t\).
Interchanging the solutions and letting \(t\rightarrow0\) gives
\(v_1=v_2\).

For \(0<\alpha<1-n/p\) the solution \(v\) belongs to
\(C^{1,\alpha}(\overline\Omega)\) by Sobolev embedding. To improve
its regularity, we write the equation as
	\begin{equation}\label{eq:schauder-principal-form}
		-a_{ij}v_{ij} = f - b_iv_i - cv - \beta_\eps(v - \psi) + \beta_\varepsilon(\varphi - v).
 	\end{equation}
If \(g\) denotes the right-hand side of \eqref{eq:schauder-principal-form},
then $g \in C^{0, \alpha}(\overline\Omega)$, so the linear Dirichlet
problem with this right-hand side and zero boundary values has a
$C^{2, \alpha}(\overline\Omega)$ solution \cite[Theorem~6.14]{GT01}.
Uniqueness for the linear problem identifies this solution with \(v\),
so we may differentiate \(g\) to obtain
\begin{align*}
 g_{k} = {}& f_{k} - b_{i, k}v_{i} - b_{i} v_{ik} - c_kv - cv_{k}\\
       &-\beta_\varepsilon'(v - \psi)(v_k - \psi_k)
        +\beta_\varepsilon'(\varphi - v)(\varphi_{k} - v_k).
\end{align*}
For \(w = v - \psi\) and \(w = \varphi - v\) we have
\begin{equation*}
 [\beta'_\varepsilon(w) w_k]_\alpha \leq \norm{\beta'_\varepsilon(w)}_\infty[w_{k}]_\alpha
        +\bigl\lVert w_k \bigr\rVert_\infty\sup_{w(\overline\Omega)}|\beta''_\varepsilon|[w]_\alpha .
\end{equation*}
It follows that \(g \in C^{1, \,\alpha}(\overline\Omega)\), and since
the boundary is \(C^{4}\), we obtain \(v \in C^{3, \alpha}(\overline\Omega)\)
by \cite[Theorem~6.19, \(k = 1\)]{GT01}. Since the right-hand side is now locally
of class \(C^{2, \alpha}\), a further application of the interior
Schauder estimates gives \(v \in C^4(\Omega)\).
\end{proof}

\section{A quadratic expression for the second derivatives}\label{sec:adapted}

Flattening the boundary by a \(C^4\) map preserves uniform
ellipticity and the \(C^2\) regularity of the coefficients.
We retain the notation for the transformed coefficients and
bounds. We work in the cylinder
\begin{equation}\label{eq:cylinder}
 \mathcal C_1^+ = B'_1\times(0, 1)
\end{equation}
and impose the condition \(u = 0\) on \(\Gamma_1 = B'_1\times\{0\}\).
Although we assume that
$u \in C^{4}(\mathcal C_1^+)\cap C^{3}(\overline{\mathcal C_{1}^+})$
in the calculations below, the constants in the estimates depend only
on the ellipticity constants, the \(C^{2}\) bounds on the data and
coefficients, and \eqref{eq:lower-order}.

Separating the tangential and normal derivatives on \(\Gamma_1\), we have
\begin{align*}
 a_{k\ell}u_{k\ell}
 &=a_{\alpha\mu}u_{\alpha\mu} + 2\sum_{i < n}a_{in}u_{in} + a_{nn}u_{nn},
\end{align*}
and
\begin{align*}
b_{i} u_i&=b_\alpha u_\alpha + b_nu_{n} .
\end{align*}
Since \(u_\alpha = u_{\alpha\mu} = 0\) and both penalties vanish
on \(\Gamma_1\), the equation reduces to
\begin{equation*}
 a_{nn}u_{nn} + 2\sum_{i < n}a_{in}u_{in} = b_nu_{n} - f .
\end{equation*}
As $a_{nn} \geq \theta$ throughout the cylinder, we may put
\begin{equation}\label{eq:kappa-d-e}
 	\kappa_i = \frac{a_{in}}{a_{nn}}\quad(1 \leq i < n),
 	\qquad d = \frac{b_{n}}{a_{nn}}, \,
	\qquad e = \frac{f}{a_{nn}},
\end{equation}
and define
\begin{equation*}
	z = u_{nn} + 2\kappa_\alpha u_{\alpha n} - du_n + e,
\end{equation*}
and
\begin{equation*}
 \mathbf Y = \bigl((u_{ij})_{(i, j) \ne (n, n)}, z\bigr).
\end{equation*}
With this choice of the last component of \(\mathbf Y\), the expression
in \eqref{eq:intro-Q} takes the form
\begin{equation}\label{eq:YQ-def}
 \mathcal{Q} = |\mathbf Y|^2 .
\end{equation}
Thus \(\sqrt{\mathcal Q(x)}=|\mathbf Y(x)|\) is the Euclidean
length of \(\mathbf Y(x)\) at each point \(x\). In particular,
\(|z|\) and every \(|u_{ij}|\) with \((i,j)\ne(n,n)\) are bounded
by \(\sqrt{\mathcal Q}\). On \(\Gamma_1\) the last component
vanishes, so that differentiating its square in any direction
gives zero there, even though the normal derivative of \(z\)
need not vanish. In the whole cylinder we have
\begin{align*}
  |du_n - e|&\leq \theta^{-1}
       (\bigl\lVert b_n \bigr\rVert_\infty\norm{Du}_\infty + \norm f_\infty),
\end{align*}
and
\begin{align*}
  |2\kappa_\alpha u_{\alpha n}|^{2}
 &\leq 4\sum_{\alpha < n}\kappa_\alpha^2\sum_{\mu < n}u_{\mu n}^{2} .
\end{align*}

\begin{lemma}[Control of the second derivatives]\label{lem:equivalence}
	There exist constants \(\lambda_{0} > 0\) and \(C > 0\) for which
	\begin{equation}\label{eq:Q-equivalence}
 		\lambda_{0}|D^2u|^{2} - C \leq \mathcal{Q} \leq C(1+|D^2u|^{2})
		\qquad\text{in }\mathcal C_{1}^+.
 	\end{equation}
	These constants depend only on \(n, \theta, \Theta\), the bounds for
    \(b_n\) and \(f\) in \(L^\infty\), and the bound in
	\eqref{eq:lower-order}.
\end{lemma}

\begin{proof}
By the preceding estimates and the definition of \(z\), we have
\begin{align*}
z^2&\leq3u_{nn}^2 + 12\big(\sum_{\mu < n}\kappa_\mu^2\big)
                    \sum_{\alpha < n}u_{\alpha n}^{2} + C,
\end{align*}
and consequently
\begin{align*}
\mathcal{Q}&=|D^2u|^2 - u_{nn}^2 + z^2 \leq C(1+|D^2u|^2).
\end{align*}
For the lower bound on \(\mathcal{Q}\), it suffices to estimate the only
second derivative missing from the sum of squares in \(\mathcal{Q} - z^2\).
Indeed, solving for \(u_{nn}\) in the definition of \(z\), we obtain
	\[\begin{aligned}
 		u_{nn}^2
		&=\bigl(z - 2\kappa_\alpha u_{\alpha n} + du_n - e\bigr)^{2}\\
		&\leq C z^{2} + C\sum_{\alpha = 1}^{n - 1}u_{\alpha n}^{2} + C
		\leq C\mathcal{Q} + C.
 	\end{aligned}\]
	Since the squares of the other entries sum to \(\mathcal{Q} - z^2\), adding
	them to both sides gives the desired lower bound for \(\mathcal{Q}\).
\end{proof}

Differentiating the coefficients as well as the solution gives
	\begin{equation}\label{eq:L0-uk}
 		L_0 u_{k} = \partial_k(L_{0} u)
		+a_{ij, k} u_{ij} - b_{i, k} u_i,
	\end{equation}
 	whereas two differentiations give
	\begin{align*}
 		L_0 u_{k\ell}
 		={}&\partial_{k\ell}(L_0 u)
 		+a_{ij, k} u_{ij\ell} + a_{ij, \ell} u_{ijk}
		+a_{ij, k\ell}u_{ij}\\
 		&-b_{i, k} u_{i\ell} - b_{i, \ell} u_{ik}
 		-b_{i, k\ell}u_{i}.
	\end{align*}
As \(L_0 u = f - cu - \overline{\beta_\varepsilon} + \underline{\beta_\varepsilon}\), we shall also use the identity
	\begin{equation*}
		(f - cu)_{k\ell}
		=f_{k\ell} - c_{k\ell}u - c_k u_\ell - c_\ell u_k - cu_{k\ell}.
	\end{equation*}
Combining this with \((f - cu)_k = f_k - c_k u - cu_k\), we obtain
\begin{align*}
 |D(f - cu)|+|D^2(f - cu)|&\leq C(1+|D^2u|).
\end{align*}
Similarly, since the coefficients have bounded derivatives up to
order two, the two commutator identities above give
\begin{align*}
 |L_{0} u_k - \partial_kL_0 u|&\leq C(1+|D^2u|),
\end{align*}
and
\begin{align*}
 |L_0 u_{k\ell} - \partial_{k\ell}L_0 u|
 &\leq C(1+|D^2u|+|D^3u|).
\end{align*}

When we multiply $\mathcal{Q}$ by a cutoff function in the next section, we shall need
to estimate the terms in which a derivative falls on the cutoff.
For this purpose we note that \eqref{eq:YQ-def} gives
\begin{align*}
\mathcal{Q}_i&=2\mathbf Y\cdot\partial_{i}\mathbf Y,
\end{align*}
and
\begin{align*}
 |D\mathcal{Q}|^2&=4\sum_i(\mathbf Y\cdot\partial_{i}\mathbf Y)^2
 \leq4\mathcal{Q}\sum_{i}|\partial_{i}\mathbf Y|^2.
\end{align*}
In view of this estimate, we retain a negative multiple of
$|D\mathbf Y|^2$ in the next lemma so as to absorb the term in
which the cutoff and \(\mathcal{Q}\) are each differentiated once.

\begin{lemma}[A differential inequality for \(\mathcal{Q}\)]\label{lem:Q-differential}
 	One can find constants $\nu_2 > 0$ and \(C > 0\), neither of them depending
	on \(\varepsilon\), such that
 	\begin{align}
		L_{0} \mathcal{Q} \leq {}&-\theta|D\mathbf Y|^{2} - \nu_2|D^3u|^{2}
		+C\bigl(1+|D^2u|^{2}\bigr)\notag\\
 		&-\beta_\varepsilon'(r)(\mathcal{Q} - C) - \beta_\varepsilon'(s)(\mathcal{Q} - C)\notag\\
 		&+C\sqrt{\mathcal{Q}}\bigl(\beta_\varepsilon''(r)|Dr|^2
		+\beta_\varepsilon''(s)|Ds|^2\bigr)
		\qquad\text{in }\mathcal C_{1}^+.
		\label{eq:L0Q-strong}
	\end{align}

\end{lemma}

\begin{proof}
For a scalar coefficient \(g\) and a smooth $v$, the product rule gives
\begin{align*}
 (gv)_{ij}&=g_{ij}v + g_{i} v_j + g_{j} v_i + gv_{ij},
\end{align*}
and
\begin{align*}
 L_{0}(gv)&=v\Lzero g + g L_{0} v - 2a_{ij}g_{i} v_{j} .
\end{align*}
In \(z\) the coefficients of \(u_{\alpha n}\) and \(u_n\) are
\(2\kappa_\alpha\) and \( - d\), respectively. Applying the product rule to
each of these two terms and collecting the derivatives of the
coefficients, we obtain
 	\begin{align*}
		L_{0} z
		={}&L_{0} u_{nn} + 2\kappa_\alpha L_0 u_{\alpha n}
		-d L_{0} u_n\\
		&+2(\Lzero\kappa_\alpha)u_{\alpha n}
		-4a_{ij}(\kappa_\alpha)_{i} u_{\alpha nj}\\
		&-(L_{0} d)u_{n} + 2a_{ij}d_i u_{nj} + L_0 e.
	\end{align*}
To estimate the derivatives of the quotients in \eqref{eq:kappa-d-e},
take \(g = \kappa_i\) for \(1 \leq i < n\), \(g = d\) or \(g = e\).
Then \(a_{nn}g\) is \(a_{in}\), \(b_n\) or \(f\), respectively. In particular, for
\(1 \leq p, q \leq n\) we have
\[
 a_{nn}g_p = (a_{nn}g)_p - a_{nn, p}g
\]
and
\[
 a_{nn}g_{pq} = (a_{nn}g)_{pq}
   -a_{nn, p}g_q - a_{nn, q}g_p - a_{nn, pq}g.
\]
Since \(a_{nn} \geq \theta\), we first bound \(g\), then \(g_p\)
and finally \(g_{pq}\) in terms of the \(C^2\) norms and the
local ellipticity constant \(\theta\), without requiring
\(a_{in}\) to vanish on \(\Gamma_1\).
	
	For each \(k\), the only entry of \(\partial_kD^2u\) missing
	from \(\partial_k\mathbf Y\) is the \(nn\) entry. To recover it,
	we differentiate the identity for $u_{nn}$ and obtain
	\begin{align*}
		u_{nnk}
		={}&z_{k} - 2\kappa_\alpha u_{\alpha nk}
		-2(\kappa_\alpha)_{k} u_{\alpha n}\\
		&+d u_{nk} + d_k u_n - e_{k}.
 	\end{align*}
	By the definition of \(\mathbf Y\), we have
	\begin{equation*}
 		|D\mathbf Y|^{2}
		=\sum_{k = 1}^{n}\sum_{(i, j) \ne (n, n)}u_{ijk}^{2}
		+\sum_{k = 1}^n z_k^2.
	\end{equation*}
By the Cauchy--Schwarz inequality and the bounds on the coefficients,
we have
\begin{align*}
  |2\kappa_\alpha u_{\alpha nk}|^{2}
 &\leq4\Big(\sum_{\alpha < n}\kappa_\alpha^{2}\Big)
                \sum_{\mu < n}u_{\mu nk}^2,
\end{align*}
and
\begin{align*}
 | - 2(\kappa_\alpha)_{k} u_{\alpha n} + d u_{nk} + d_{k} u_n - e_{k}|
 &\leq C(1+|D^2u|).
\end{align*}
Squaring the expression for \(u_{nnk}\) and summing over \(k\), we obtain
	\[\begin{aligned}
		\sum_{k = 1}^n u_{nnk}^2
		&\leq C\sum_{k = 1}^{n} z_{k}^{2}
		+C\sum_{k = 1}^n\sum_{\alpha = 1}^{n - 1}u_{\alpha nk}^{2}
		+C(1+|D^2u|^2)\\
		&\leq C|D\mathbf Y|^2 + C(1+|D^2u|^{2}).
	\end{aligned}\]
	Each mixed entry in the second sum is a component of
	\(D\mathbf Y\), as $\alpha < n$, so we may add the estimates for the other entries to obtain
 	\[\begin{aligned}
		|D^3u|^2
		&=\sum_{k = 1}^{n}\sum_{(i, \,j) \ne (n, \,\,\,n)}u_{ijk}^2
		+\sum_{k = 1}^{n} u_{nnk}^{2}\\
		&\leq C|D\mathbf Y|^{2} + C(1+|D^2u|^{2}).
	\end{aligned}\]
It follows that
	\begin{equation}\label{eq:DY-coercivity}
		|D\mathbf Y|^{2} \geq C^{-1}|D^3u|^2 - C\bigl(1+|D^2u|^2\bigr).
	\end{equation}
Let \(Y^1,\ldots,Y^{n^2}\) be the components of \(\mathbf Y\).
With \(L_0\mathbf Y=(L_0 Y^a)_{a=1}^{n^2}\), the product rule gives
 	\begin{equation}\label{eq:L0Q-exact}
		L_0 \mathcal{Q} = 2\mathbf Y\cdot L_0\mathbf Y
		-2a_{ij}\partial_{i}\mathbf Y\cdot\partial_j\mathbf Y.
	\end{equation}
With \(M^{\mathsf T}\) denoting the transpose of \(M\),
ellipticity applied to the column vectors \(DY^a\) gives
\begin{equation*}
 a_{ij}\partial_{i}\mathbf Y\cdot\partial_j\mathbf Y
   =\sum_{a} (DY^a)^{\mathsf T}A DY^{a} \geq \theta\sum_{a} |DY^a|^{2}.
\end{equation*}
We therefore retain half of the resulting negative term for
the estimate involving the cutoff and apply
\eqref{eq:DY-coercivity} to the other half to obtain
 	\begin{align*}
 		-2a_{ij}\partial_i\mathbf Y\cdot\partial_{j}\mathbf Y
		&\leq - 2\theta|D\mathbf Y|^2\\
 		&\leq - \theta|D\mathbf Y|^2 - 2\nu_{2}|D^3u|^{2}
		+C\bigl(1+|D^2u|^2\bigr).
 	\end{align*}
To estimate the terms in \(2\mathbf Y\cdot\Lzero\mathbf Y\) which
do not involve derivatives of the penalties, we use
\(|\mathbf Y|\leq C(1+|D^2u|)\) and the bounds for the commutators
above. Young's inequality then gives
\begin{align*}
 &C(1+|D^2u|)(1+|D^2u|+|D^3u|)\\
 \leq{}& C(1+|D^2u|)^2+C(1+|D^2u|)|D^3u|\\
 \leq{}& \nu_2|D^3u|^2+C_{\nu_2}(1+|D^2u|^2).
\end{align*}
	
	It remains to estimate the penalty terms, for which the chain rule gives
\begin{align*}
 \partial_i\beta_\varepsilon(w)&=\varepsilon^{-1}\beta'(w/\eps)w_{i},
\end{align*}
and
\begin{equation*}\begin{aligned}
 \partial_{ij}\beta_\varepsilon(w)&=\varepsilon^{-1}\beta'(w/\varepsilon)w_{ij}
                        +\varepsilon^{-2}\beta''(w/\varepsilon)w_iw_j\\
 &=\beta_\varepsilon'(w)w_{ij} + \beta_\varepsilon''(w)w_iw_j .
\end{aligned}\end{equation*}
For \(w = r, \,s\) we write the contraction
\begin{equation*}
 B(w) = \sum_{(i, \,j) \ne (n, n)}u_{ij}w_iw_j
          +z(w_n^{2} + 2\kappa_\alpha w_\alpha w_n).
\end{equation*}
With $D'w = (w_{1}, \ldots, w_{n - 1})$, the rank-one entries for \(w = r, s\) satisfy
\begin{align*}
\sum_{(i, j) \ne (n, \,n)}w_{i}^2w_{j}^{2}&=|Dw|^{4} - w_{n}^{4},
\end{align*}
and
\begin{align*}
 (w_{n}^2 + 2\kappa_\alpha w_\alpha w_n)^{2}
 &\leq 2w_n^{4} + 8\sum_{\alpha < n}\kappa_\alpha^2\,|D'w|^2w_{n}^{2}\\
 &\leq 2w_n^{4} + 2\sum_{\alpha < n}\kappa_\alpha^2\,\,|Dw|^{4}.
\end{align*}
Applying the Cauchy--Schwarz inequality and using these two estimates, we obtain
\begin{equation*}\begin{aligned}
 |B(w)|^{2}
 &\leq \mathcal{Q}\left[\sum_{(i, j) \ne (n, n)}w_i^2w_j^{2}+
                       (w_n^2 + 2\kappa_\alpha w_\alpha w_n)^2\right]\\
 &\leq C \mathcal{Q}|Dw|^{4} .
\end{aligned}\end{equation*}
Although the two contractions enter with opposite signs, the
convexity of the penalty allows us to apply the preceding bound
to each of them separately. In fact, we have
\[\begin{aligned}
-2\beta_\varepsilon''(r)B(r) + 2\beta_\varepsilon''(s)B(s)
 &\leq2\beta_\varepsilon''(r)|B(r)| + 2\beta_\varepsilon''(s)|B(s)|\\
 &\leq C\sqrt{\mathcal{Q}}\big(\beta_\varepsilon''(r)|Dr|^{2} + \beta_\varepsilon''(s)|Ds|^{2}\big).
\end{aligned}\]
	For the terms carrying a factor \(\beta_\varepsilon'(r)\) we substitute \(r = u - \psi\), which gives
 	\begin{align*}
		&-2\beta_\varepsilon'(r)
 		\left[\sum_{(i, j) \ne (n, n)}u_{ij}r_{ij}
 		+z(r_{nn} + 2\kappa_\alpha r_{\alpha n} - dr_n)\right]\\
 		={}&-2\beta_\varepsilon'(r)
		\left[\mathcal{Q} - \sum_{(i, \,j) \ne (n, \,n)}u_{ij}\psi_{ij}
		-z(\psi_{nn} + 2\kappa_\alpha\psi_{\alpha n} - d\psi_n + e)\right]\\
		\leq{}&-2\beta_\varepsilon'(r)(\mathcal{Q} - C\sqrt{\mathcal{Q}})
 		\leq - \beta_\varepsilon'(r)(\mathcal{Q} - C).
	\end{align*}
The lower penalty enters the equation with a positive sign, but since
$s = \varphi - u$, the normal entry now takes the form
\[\begin{aligned}
 s_{nn} + 2\kappa_\alpha s_{\alpha n} - ds_n
  &=\varphi_{nn} + 2\kappa_\alpha\varphi_{\alpha n} - d\varphi_n
                       -(u_{nn} + 2\kappa_\alpha u_{\alpha n} - du_{n})\\
&=\varphi_{nn} + 2\kappa_\alpha\varphi_{\alpha n} - d\varphi_{n} + e - z .
\end{aligned}\]
Consequently, the coefficient of \(\mathcal{Q}\) is again nonpositive,
since the change of sign in the equation is offset by the one
in the definition of \(s\). More precisely, we have
	\begin{equation*}\begin{aligned}
		&2\beta_\eps'(s)
		\left[\sum_{(i, j) \ne (n, \,n)}u_{ij}s_{ij}
		+z(s_{nn} + 2\kappa_\alpha s_{\alpha n} - ds_n)\right]\\
		={}&-2\beta_\varepsilon'(s)
		\left[\mathcal{Q} - \sum_{(i, j) \ne (n, \,n)}u_{ij}\varphi_{ij}
		-z(\varphi_{nn} + 2\kappa_\alpha\varphi_{\alpha n} - d\varphi_{n} + e)\right]\\
 		\leq{}&-\beta_\varepsilon'(s)(\mathcal{Q} - C).
	\end{aligned}\end{equation*}
	Within each bracket the terms other than \(\mathcal{Q}\) are bounded in absolute value
	by \(C\sqrt{\mathcal{Q}}\), as follows from the \(C^{2}\) bounds on the obstacles.
	For instance, by the Cauchy--Schwarz inequality we have
 	\[\begin{aligned}
		&\left|\sum_{(i, \,\,j) \ne (n, \,\,n)}u_{ij}\psi_{ij}
		+z(\psi_{nn} + 2\kappa_\alpha\psi_{\alpha n} - d\psi_{n} + e)\right|\\
		\leq{}&\sqrt{\mathcal{Q}}\left[
		\sum_{(i, \,\,\,j) \ne (n, \,\,n)}\psi_{ij}^2
		+(\psi_{nn} + 2\kappa_\alpha\psi_{\alpha n} - d\psi_{n} + e)^{2}
		\right]^{1/2}
		\leq C\sqrt{\mathcal{Q}}.
	\end{aligned}\]
Since the same estimate holds with \(\varphi\) in place of \(\psi\),
we can absorb the linear error in both cases by completing the
square, which gives
\[
 -2\mathcal{Q} + 2C\sqrt{\mathcal{Q}} = - \mathcal{Q} + C^{2} - (\sqrt{\mathcal{Q}} - C)^2 \leq - \mathcal{Q} + C^{2} .
\]
 	
Substituting the estimates for both penalties and the remaining terms
into \eqref{eq:L0Q-exact}, we obtain \eqref{eq:L0Q-strong}.
\end{proof}

The equation for \(u\) and the definitions of \(r\) and \(s\) give
\begin{align*}
 L_0 r&= f - cu - \overline{\beta_\varepsilon} + \underline{\beta_\varepsilon} - L_0\psi,
\end{align*}
and
\begin{align*}
 L_{0} s&=L_0\varphi - f + cu + \overline{\beta_\varepsilon} - \underline{\beta_\varepsilon}.
\end{align*}
In view of \eqref{eq:lower-order}, it follows that
\begin{align*}
 |L_{0} r|+|L_0 s|&\leq C.
\end{align*}
Applying \(L_0\) to the penalties themselves and using the
preceding bound together with ellipticity and the convexity
of the penalty, we obtain
\begin{align}
	L_0(\overline{\beta_\varepsilon} + \underline{\beta_\varepsilon})
 	={}&\beta_\varepsilon'(r)L_{0} r + \beta_\varepsilon'(s)L_0 s
	-\beta_\varepsilon''(r)a_{ij}r_ir_{j}
	-\beta_\varepsilon''(s)a_{ij}s_is_j\notag\\
 	\leq{}&C\bigl(\beta_\varepsilon'(r) + \beta_\varepsilon'(s)\bigr)
	-\theta\bigl(\beta_\varepsilon''(r)|Dr|^{2}
 	+\beta_\varepsilon''(s)|Ds|^2\bigr).
	\label{eq:L0-penalties}
\end{align}
For the gradient term we use
\begin{align*}
 (|Du|^2)_{i}&=2u_{k} u_{ki},
\end{align*}
and
\begin{align*}
 (|Du|^2)_{ij}&=2u_{ki}u_{kj} + 2u_{k} u_{kij}.
\end{align*}
It follows that
\begin{align*}
 L_{0} |Du|^2&=2u_k L_{0} u_{k} - 2a_{ij}u_{ki}u_{kj}.
\end{align*}
Substituting \eqref{eq:L0-uk} into this identity, we obtain
\begin{align*}
	L_0|Du|^{2}
	={}&-2a_{ij}u_{ki}u_{kj} + 2u_{k}(f - cu)_k
	+2u_k a_{ij, k} u_{ij} - 2u_{k}b_{i, k} u_{i}\\
	&-2\beta_\eps'(r)Du\cdot Dr
	+2\beta_\varepsilon'(s)Du\cdot Ds.
\end{align*}
Ellipticity on each row of the Hessian gives
\begin{equation*}
	a_{ij}u_{ki}u_{kj} \geq \theta\sum_{k = 1}^{n}\sum_{i = 1}^n u_{ki}^{2}
	=\theta|D^2u|^{2}.
\end{equation*}
Since \(D(f - cu) = Df - uDc - cDu\), we have by \eqref{eq:lower-order}
\[
 |D(f - cu)| \leq |Df| + C_0(|Dc|+|c|).
\]
For the three terms in the first line following the elliptic term,
the Cauchy--Schwarz inequality now gives
\begin{align*}
 &|2u_k(f - cu)_k|+|2u_k a_{ij, k} u_{ij}|+|2u_k b_{i, k} u_i|\\
 &\qquad \leq 2|Du|\bigl(|D(f - cu)|+|DA|\,|D^2u|+|Db|\,|Du|\bigr)
 \leq C(1+|D^2u|).
\end{align*}
It remains to estimate the scalar products in the second line.
Squaring \(Du - Dr = D\psi\) and \(Du + Ds = D\varphi\), respectively,
we obtain
\begin{equation*}
	-2Du\cdot Dr = -|Du|^{2}+|D\psi|^2-|Dr|^{2},
\end{equation*}
and
\begin{equation*}
 	2Du\cdot Ds = -|Du|^2+|D\varphi|^2-|Ds|^{2}.
\end{equation*}
By the monotonicity of the penalty and the bounds on the obstacle
gradients, we have
\begin{equation*}
 -\bigl(\beta_\varepsilon'(r) + \beta_\varepsilon'(s)\bigr)|Du|^2 \leq 0,
\end{equation*}
and
\begin{equation*}
 |D\varphi|^2+|D\psi|^2 \leq C.
\end{equation*}
Combining these estimates, we obtain
\begin{align}
	L_0|Du|^{2} \leq {}&-\theta|D^2u|^{2} + C(1+|D^2u|)\notag\\
	&+\beta_\varepsilon'(r)(C-|Dr|^2)
	+\beta_\varepsilon'(s)(C-|Ds|^{2}).
	\label{eq:L0-gradient}
\end{align}

\section{The estimate near the boundary}
\label{sec:boundary}

To estimate the mixed derivatives \(u_{\alpha n}\) on \(\Gamma_1\),
we differentiate the auxiliary function in the direction suggested by
the boundary identity
\[
 \partial_nu_n + 2\kappa_\alpha\partial_\alpha u_n = du_n - e
 \qquad\text{on }\Gamma_1.
\]

\begin{proposition}[Local boundary estimate]\label{prop:local}
Suppose that \(u \in C^4(\mathcal C_1^+)\cap C^3(\overline{\mathcal C_1^+})\)
solves the equation in \eqref{eq:main-problem} in \(\mathcal C_1^+\)
and vanishes on \(\Gamma_1\). Assume \ref{ass:coeff}
on \(\overline{\mathcal C_1^+}\) and interpret \ref{ass:obstacles}
in these coordinates as
\[
 \varphi \leq \psi \quad\text{in }\mathcal C_1^+
 \qquad\text{and}\qquad
 \varphi \leq 0 \leq \psi \quad\text{on }\Gamma_1 .
\]
Suppose that the penalty \(\beta\) satisfies
\ref{ass:beta}. If \eqref{eq:lower-order} holds in \(\mathcal C_1^+\)
with constant \(C_0\), there are \(r_0 \in (0, 1)\) and \(C > 0\) such that
	\begin{equation}\label{eq:local-estimate}
		\sup_{\mathcal C_{r_{0}}^+}\abs{D^2u} \leq C.
\end{equation}
	Both constants depend only on these data and on $C_0$, independently
	of $\varepsilon$ and of the penalty function.
\end{proposition}

\begin{proof}
	The cutoff must have vanishing derivative in the direction
	$(2\boldsymbol\kappa, 1)$ on \(\Gamma_1\), where
	\(\boldsymbol\kappa = (\kappa_{1}, \ldots, \,\kappa_{n - 1})\).
	For each \(\mu < n\) we have
 	\[
	 \left.(\partial_n + 2\kappa_\alpha\partial_\alpha)
 	       (x_\mu - 2x_{n}\kappa_\mu(x', \,0))\right|_{x_{n} = 0}
	   = - 2\kappa_\mu(x', 0) + 2\kappa_\mu(x', \,0) = 0.
	\]
	Choose $\delta > 0$ so small that
	\[
 		\delta\bigl(1 + 2\sup_{B_1'}\lvert \boldsymbol\kappa(x', 0) \rvert\bigr)
		<\frac12, \,
 	\]
	and fix a radial cutoff \(\zeta\) satisfying
	\begin{equation*}
		\zeta \in C_{c}^\infty(B_\delta), \qquad
 		0 \leq \zeta \leq 1, \qquad
 		\zeta = 1\quad\text{on }B_{\delta/2}.
	\end{equation*}
	We therefore insert the above tangential variables into the
	radial cutoff and set
 	\begin{equation}\label{eq:explicit-cutoff}
		\eta(x', \,x_n)=
		\zeta\bigl(x' - 2x_{n}\boldsymbol\kappa(x', 0), x_n\bigr).
 	\end{equation}
	Whenever $\eta(x', x_n) \ne 0$, both $x_{n}$ and
 	$\left\lvert x' - 2x_n\boldsymbol\kappa(x', 0) \right\rvert$ are smaller than \(\delta\),
	and one has
	\begin{equation*}
		\left\lvert x' \right\rvert
 		<\delta + 2\delta\sup_{B_1'}\bigl\lvert \boldsymbol\kappa(x', 0) \bigr\rvert
 		<\frac12.
	\end{equation*}
	Thus $\eta$ vanishes in a neighbourhood of the upper and lateral
	boundaries of \(\mathcal C_1^+\). To see where the cutoff is equal
	to one, choose \(r_0 > 0\) so small that
 	\begin{equation*}
 		2r_{0}\left(1 + \sup_{B_{1}'}\lvert \boldsymbol\kappa(x', \,0) \rvert\right)
		<\frac\delta2.
 	\end{equation*}
	For \((x', \,x_n) \in \overline{\mathcal C_{r_0}^+}\) we then obtain
	\[\begin{aligned}
		\bigl\lvert (x' - 2x_{n}\boldsymbol\kappa(x', \,0), \,x_{n}) \bigr\rvert
 		&\leq\left\lvert x' \right\rvert + 2x_n\abs{\boldsymbol\kappa(x', 0)} + x_n\\
		&\leq2r_0\left(1 + \sup_{B_{1}'}\left\lvert \boldsymbol\kappa(x', \,\,0) \right\rvert\right)
		<\frac\delta2.
	\end{aligned}\]
	Since \(0 \leq \zeta \leq 1\), we have \(0 \leq \eta \leq 1\) throughout
	the cylinder, and by the choice of \(\zeta\) we obtain
	\begin{equation}\label{eq:cutoff-properties}
		\eta = 1\quad\text{on }\overline{\mathcal C_{r_0}^+}.
	\end{equation}
	
Write \(T=(T^1,\ldots,T^n)\) for the argument of \(\zeta\)
in \eqref{eq:explicit-cutoff}, so that \(T^n=x_n\) and
\(T^\mu=x_\mu-2x_n\kappa_\mu(x',0)\) for \(\mu<n\).
On \(\Gamma_1\) we have
\[
 \partial_\alpha T^\mu=\delta_{\alpha\mu}
 \qquad\text{and}\qquad
 \partial_n T^\mu=-2\kappa_\mu(x',0),
\]
where the Kronecker delta \(\delta_{\alpha\mu}\) is \(1\)
if \(\alpha=\mu\) and \(0\) otherwise.
Since \(\zeta\) is even in \(x_n\), we have \(\partial_n\zeta(x', 0) = 0\),
so that differentiating \eqref{eq:explicit-cutoff} at \(x_n=0\) gives
\begin{equation*}
 \eta_n(x', \,0) = - 2\kappa_\alpha(x', \,0)\zeta_\alpha(x', 0)
\end{equation*}
and
\begin{equation*}
 \eta_\alpha(x', \,0) = \zeta_\alpha(x', \,0).
\end{equation*}
Combining these two identities gives
	\begin{equation}\label{eq:cutoff-oblique}
 		\eta_{n} + 2\kappa_\alpha\eta_\alpha = 0
		\quad\text{on }\Gamma_{1}.
	\end{equation}
	We now set
	\begin{equation*}
  M = \max_{\overline{\mathcal C_{1}^+}}\eta|D^2u|
 \end{equation*}
 and
 \begin{equation}\label{eq:rho-M-W}
  \rho = e^{Kx_n}\eta^2.
 \end{equation}
 Since the desired estimate follows at once from \eqref{eq:cutoff-properties}
 if \(M < 1\), we may assume that $M \geq 1$ and set
 	\begin{equation}\label{eq:W-def}
 		W = \rho \mathcal{Q} + \gamma M(\overline{\beta_\varepsilon} + \underline{\beta_\varepsilon} + \lvert Du \rvert^2).
	\end{equation}
	For every \(K,\gamma\geq 1\), the regularity of \(u\) and \(\eta\) gives
\(W\in C^2(\mathcal C_1^+)\cap C^1(\overline{\mathcal C_1^+})\).
We shall first choose \(K\) so as to estimate \(W\) at a maximum
point on \(\Gamma_1\). The choice of \(\gamma\) in the interior
estimate will then depend on \(K\) through the derivatives of \(\rho\).

To estimate the derivatives of \(\eta=\zeta\circ T\), we write
\(T^k_i=\partial_i T^k\) and \(T^k_{ij}=\partial_i\partial_j T^k\).
For \(1\leq i,j\leq n\) the chain rule gives
\begin{equation*}
 \eta_{ij} = (\zeta_{k\ell}\circ T)T^{k}_iT^\ell_j
                         +(\zeta_k\circ T)T^k_{ij}.
\end{equation*}
Since \(0\leq x_n\leq1\), the entries of \(DT\) and \(D^2T\) are bounded
in terms of \(1+\|\boldsymbol\kappa(\cdot,0)\|_{C^2(B'_1)}\). This and the
preceding identity give a bound for \(\|\eta\|_{C^2}\) in terms of the
same quantity and \(\|\zeta\|_{C^2}\). The curves \(\{|T(x)|=\delta/2\}\)
and \(\{|T(x)| = \delta\}\) are drawn in Figure~\ref{fig:cutoff-sections}
for the case where \(n = 2\) and \(\kappa_1 = 1/2\).
\begin{figure}[htbp]
\centering
\setlength{\unitlength}{1pt}
\begin{picture}(280,118)(-101,-17)
\thinlines
\put(-98,0){\vector(1,0){253}}
\put(0,0){\vector(0,1){96}}
\put(157,-2){$x_1$}
\put(-13,94){$x_{2}$}
\put(-83,-11){\makebox(0,0){\( - \delta\)}}
\put(-41,-11){\makebox(0,0){\( - \delta/2\)}}
\put(41,-11){\makebox(0,0){\(\delta/2\)}}
\put(82,-11){\makebox(0,0){\(\delta\)}}
\thicklines
\qbezier(82,0)(104,22)(112,41)
\qbezier(112,41)(120.1,60)(112,71)
\qbezier(112,71)(104,82)(82,82)
\qbezier(82,82)(60,82)(30,71)
\qbezier(30,71)(0,60)(-30,41)
\qbezier(-30,41)(-60,22)(-82,0)
\qbezier(41,0)(52,11)(56,20.5)
\qbezier(56,20.5)(60,30)(56,35.5)
\qbezier(56,35.5)(52,41)(41,41)
\qbezier(41,41)(30,41)(15,35.5)
\qbezier(15,35.5)(0,30)(-15,20.5)
\qbezier(-15,20.5)(-30,11)(-41,0)
\put(82,0){\vector(1,1){31}}
\put(117,29){\((1,1)\)}
\end{picture}
\caption{For \(n = 2\) and \(2\kappa_1 = 1\), the two curves
\(\{(x_{1} - x_2)^{2} + x_2^2 = r^2,\ x_2\geq0\}\) obtained by taking \(r\) equal to
\(\delta/2\) and \(\delta\) are half-ellipses. The cutoff equals one inside the
smaller half-ellipse and vanishes outside the larger one. At each intersection with the line \(\{x_2=0\}\), the tangent is
parallel to \((1,1)\), the direction of the oblique derivative
\(\mathcal{N}=\partial_1+\partial_2\).}
\label{fig:cutoff-sections}
\end{figure}
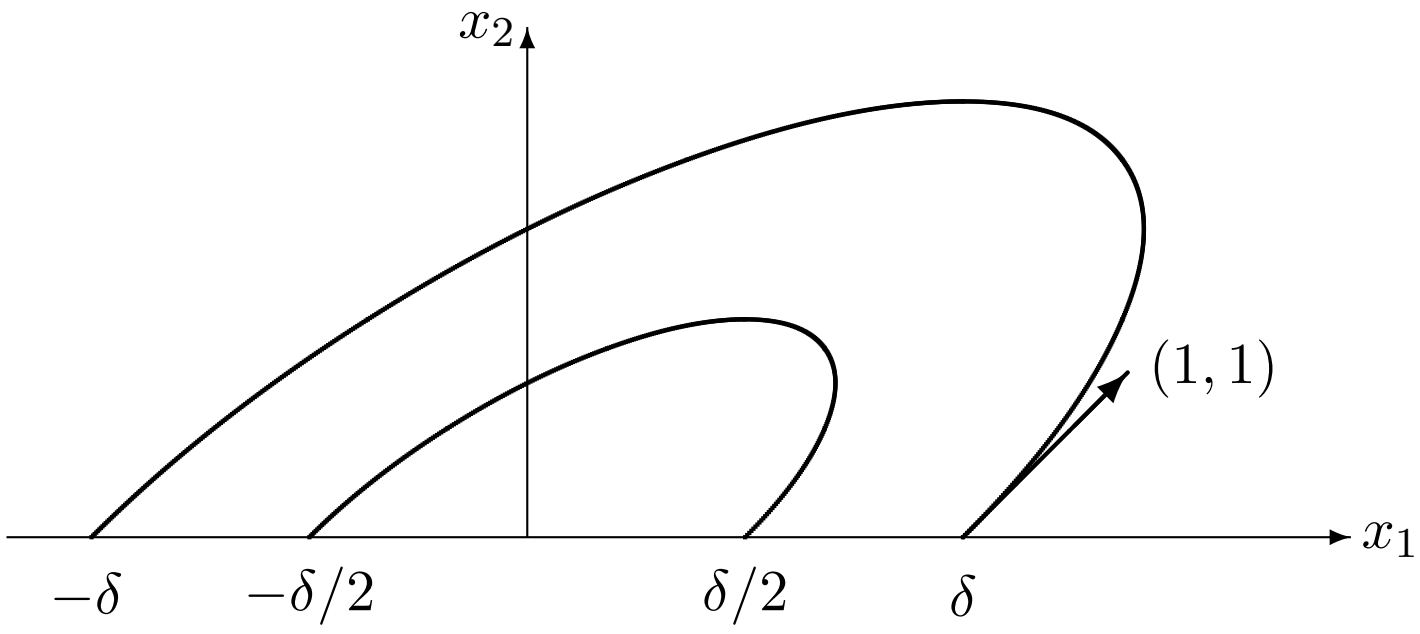
 	
Take a maximum point \(\widehat x\) of \(W\) in
\(\overline{\mathcal C_1^+}\). Wherever \(\eta=0\) we have
\(\rho \mathcal{Q}=0\), irrespective of the size of the second derivatives.
In particular, if \(\eta(\widehat x)=0\), then \eqref{eq:lower-order}
gives
\begin{equation}\label{eq:artificial-boundary}
 W(\widehat x)=\gamma M
 (\overline{\beta_\varepsilon}+\underline{\beta_\varepsilon}
              +|Du|^2)(\widehat x)\leq C\gamma M .
\end{equation}
For the rest of the proof we assume that \(\eta(\widehat x)>0\),
so that \(|\widehat x'|<1/2\) and \(0\leq\widehat x_n<\delta\)
by \eqref{eq:explicit-cutoff}.
 	
 	\emph{Step 1. Boundary maxima and the choice of \(K\).}
Suppose first that \(\widehat x=(\widehat x',0)\in\Gamma_1\).
On this part of the boundary we differentiate \(W\) in the
inward direction given by \(\mathcal{N}=\partial_n+2\kappa_\alpha\partial_\alpha\).
	Since \(\widehat x' \in B'_1\) is a maximum point of
	\(x'\mapsto W(x', 0)\), we have
\begin{equation*}
 W_\alpha(\widehat x) = 0\quad(1 \leq \alpha < n),
\end{equation*}
and, denoting the last coordinate vector by \(\mathbf e_n\), we also have
\begin{equation*}
 W(\widehat x + h\mathbf e_n) - W(\widehat x) \leq 0\quad(0 < h < 1).
\end{equation*}
It follows that
\begin{equation}\label{eq:inward-derivative-sign}
 \mathcal{N}W(\widehat x) = W_{n}(\widehat x)
 =\lim_{h \rightarrow 0^+}\,
 \frac{W(\widehat x + h\mathbf e_n) - W(\widehat x)}{h} \leq 0.
\end{equation}
	For every \(x' \in B'_1\), since \(u(x', 0) = 0\), we obtain
	from \eqref{eq:compatibility} that
\begin{equation*}
 r(x', 0) = - \psi(x', 0) \leq 0
\end{equation*}
and
\begin{equation*}
 s(x', 0) = \varphi(x', 0) \leq 0.
\end{equation*}
Differentiating the boundary values tangentially, we have
\begin{equation}\label{eq:tangential-zero}
 u_\alpha = u_{\alpha\mu} = 0,
\end{equation}
and since \(\beta_\varepsilon(t) = \beta_\varepsilon'(t) = 0\) for \(t \leq 0\),
we also obtain
\begin{equation}\label{eq:penalty-boundary-zero}
 \overline{\beta_\varepsilon} = \underline{\beta_\varepsilon} = 0
 \qquad\text{and}\qquad
 D\overline{\beta_\varepsilon} = D\underline{\beta_\varepsilon} = 0.
\end{equation}
Since the equation holds on \(\{x_n = 0\}\) by continuity, we can divide
by \(a_{nn}\) and use the preceding identities to obtain
\begin{equation}\label{eq:boundary-z-zero}
 z = \mathcal{N}u_{n} - du_n + e = 0,
\end{equation}
and the definition of \(\mathcal{Q}\) then gives
\begin{equation}\label{eq:Q-on-boundary}
 \mathcal{Q} = 2\sum_{\alpha < n}u_{\alpha n}^{2}.
\end{equation}
Since \eqref{eq:Q-on-boundary} holds only on \(\Gamma_1\), we
differentiate \eqref{eq:YQ-def} in the open cylinder before setting
\(x_n=0\). In view of \eqref{eq:tangential-zero} and
\eqref{eq:boundary-z-zero}, this gives
\begin{equation*}
 \mathcal{Q}_{k}(x', \,0) = 2\sum_{(i, j) \ne (n, n)}u_{ij}u_{ijk} + 2zz_k
            =4u_{\alpha n}u_{\alpha nk},
\end{equation*}
and hence we obtain
\begin{equation*}
 \mathcal{N}\mathcal{Q}(x', 0) = 4u_{\alpha n}\mathcal{N}u_{\alpha n}.
\end{equation*}
Since the tangential derivatives of \(u\) vanish on \(\Gamma_1\), we
deduce from \eqref{eq:boundary-z-zero} that
\begin{equation}\label{eq:N-gradient-trace}
 \mathcal{N}(\lvert Du \rvert^2) = 2u_n\mathcal{N}u_{n} = 2u_n(du_n - e),
\end{equation}
and by \eqref{eq:cutoff-oblique} we have
\begin{equation}\label{eq:N-rho}
 \mathcal{N}\rho = K\rho.
\end{equation}
We now verify the cancellation in \(\mathcal N\mathcal Q\).
The derivative \(u_{\alpha nn}\) enters through the first term in
\[
 \mathcal N u_{\alpha n}
 = u_{\alpha nn}+2\kappa_\mu u_{\alpha\mu n}.
\]
Since \eqref{eq:boundary-z-zero} holds for every \(x'\in B'_1\),
we may differentiate it in \(x_\alpha\) to obtain
\[
 u_{\alpha nn}
 =\partial_\alpha(du_n-e)
  -2(\kappa_\mu)_\alpha u_{\mu n}
  -2\kappa_\mu u_{\alpha\mu n}
 \qquad\text{on }\Gamma_1 .
\]
Substitution cancels the two terms in \(u_{\alpha\mu n}\)
and gives the following identity on \(\Gamma_1\),
\[
 \mathcal N u_{\alpha n}
 =d_\alpha u_n+d u_{\alpha n}-e_\alpha
   -2(\kappa_\mu)_\alpha u_{\mu n}.
\]
Multiplying by \(4u_{\alpha n}\) and summing over the tangential
directions, we obtain
	\begin{align}
	 \mathcal{N}\mathcal{Q}&=4u_{\alpha n}\bigl[-2(\kappa_\mu)_\alpha u_{\mu n}
 	             +d_\alpha u_{n} + d u_{\alpha n} - e_\alpha\bigr]\notag\\
	   &\geq - C(\mathcal{Q} + \sqrt{\mathcal{Q}}). \label{eq:N-Q-trace}
	\end{align}
Indeed, \(2|D'u_n|^2=\mathcal{Q}\) on \(\Gamma_1\) by
\eqref{eq:Q-on-boundary}, and the Cauchy--Schwarz inequality gives
\[
 |u_{\alpha n}(\kappa_\mu)_\alpha u_{\mu n}|
 \leq |D'\boldsymbol\kappa|\,|D'u_n|^2
\]
and
\[
 |u_{\alpha n}(d_\alpha u_n-e_\alpha)|
 \leq |D'u_n|\bigl(C_0|D'd|+|D'e|\bigr).
\]

	On \(\Gamma_1\) both penalty gradients vanish by
\eqref{eq:penalty-boundary-zero}. Applying \(\mathcal{N}\) to \eqref{eq:W-def}
and using \eqref{eq:N-gradient-trace}, \eqref{eq:N-rho} and
\eqref{eq:N-Q-trace}, we obtain
	\begin{align}
	 \mathcal{N}W&=\rho \mathcal{N}\mathcal{Q} + K\rho \mathcal{Q} + 2\gamma M u_n(du_{n} - e)\notag\\
	   &\geq (K - C)\rho \mathcal{Q} - C\rho\sqrt{\mathcal{Q}} - C\gamma M. \label{eq:N-W-trace}
	\end{align}
We choose \(K\geq C+1\), where \(C\) is the constant multiplying
\(\rho \mathcal{Q}\) in the error term in \eqref{eq:N-W-trace}. This choice
does not involve \(\gamma\). On \(\Gamma_1\) we have
\(\rho=\eta^2\leq1\), whence
\[
 (K-C)\rho \mathcal{Q}-C\rho\sqrt{\mathcal{Q}}
 \geq \tfrac12\rho \mathcal{Q}+\tfrac12\rho(\sqrt{\mathcal{Q}}-C)^2-\tfrac12 C^2
 \geq \tfrac12\rho \mathcal{Q}-\tfrac12 C^2 .
\]
Since \(\gamma M\geq1\), we obtain
	\begin{equation}\label{eq:Wn-simplified}
	 \mathcal{N}W \geq \tfrac12\rho \mathcal{Q} - C\gamma M\qquad\text{on }\Gamma_{1} .
	\end{equation}
At \(\widehat x\) the left hand side is nonpositive by
\eqref{eq:inward-derivative-sign}. Since \(Du=u_n\mathbf e_n\) on
\(\Gamma_1\) and both penalties vanish there, it follows from
\eqref{eq:Wn-simplified} that
\begin{equation}\label{eq:boundary-W-bound}
 \begin{aligned}
 W(\widehat x)
 &=\rho(\widehat x)\mathcal{Q}(\widehat x)+\gamma M u_n(\widehat x)^2\\
 &\leq 2\mathcal{N}W(\widehat x)+(2C+C_0^2)\gamma M
 \leq (2C+C_0^2)\gamma M .
 \end{aligned}
\end{equation}

\emph{Step 2. Interior maxima and the choice of \(\gamma\).}
Let \(\widehat x\in\mathcal C_1^+\) and \(\eta(\widehat x)>0\).
In estimating the product term in \(L_0(\rho\mathcal Q)\),
we shall need a bound on \(|D\rho|^2/\rho\) at \(\widehat x\)
which is independent of how small \(\eta(\widehat x)\) is.
Indeed, differentiating \eqref{eq:rho-M-W}, we obtain
\[
 D\rho=e^{Kx_n}\eta(2D\eta+K\eta\mathbf e_n),
\]
and consequently
\[
 |D\rho|^2=\rho\,e^{Kx_n}|2D\eta+K\eta\mathbf e_n|^2
 \leq C_K\rho .
\]
The second derivatives need only be bounded. In fact, we have
\begin{align*}
 e^{-Kx_n}L_0\rho
 &=L_0(\eta^2)-2K a_{in}\partial_i(\eta^2)
                     +(Kb_n-K^2a_{nn})\eta^2\\
 &=2\eta L_0\eta-2a_{ij}\eta_i\eta_j
       -4K\eta a_{in}\eta_i+(Kb_n-K^2a_{nn})\eta^2 ,
\end{align*}
so that \(|L_0\rho|\leq C_K\). We shall also use the following
consequence of Lemma~\ref{lem:equivalence} and the definition
of \(M\), namely,
	\begin{equation}\label{eq:rho-estimates}
		\rho\left\lvert \mathbf Y \right\rvert
 		\leq C_{K}\bigl(\eta^2 + \eta(\eta\left| D^2u \right|)\bigr)
		\leq C_{K}(1 + M) \leq C_KM.
	\end{equation}
	
At \(\widehat x\) we have \(DW = 0\) and \( - D^2W \geq 0\).
Consequently, the ellipticity in \eqref{eq:ellipticity} gives
\begin{equation}\label{eq:interior-maximum-sign}
 L_0W(\widehat x) = \operatorname{Tr}\bigl(A(\widehat x)
                       (-D^2W(\widehat x))\bigr) \geq 0 .
\end{equation}
To use \eqref{eq:interior-maximum-sign}, we write
\begin{equation}\label{eq:LrhoQ}
 L_0(\rho \mathcal{Q}) = \rho L_0\mathcal{Q} + \mathcal{Q} L_0\rho - 2\langle A D\rho, D\mathcal{Q}\rangle .
\end{equation}
It remains to control the last term in \eqref{eq:LrhoQ}, since
\(L_0\rho\) is bounded. Differentiating \(\mathcal{Q}=|\mathbf Y|^2\)
and applying the Cauchy--Schwarz inequality, we obtain
\[
 |D\mathcal{Q}|^2=4\sum_{j=1}^n|\mathbf Y\cdot\partial_j\mathbf Y|^2
 \leq4\mathcal{Q}|D\mathbf Y|^2 .
\]
We use \(|D\rho|\leq C_K\sqrt\rho\) and apply Young's inequality
to the product of \(\sqrt{\mathcal{Q}}\) and \(\sqrt\rho\,|D\mathbf Y|\) to get
\begin{align}\label{eq:cutoff-cross}
 -2\langle A D\rho, D\mathcal{Q}\rangle
 &\leq 4\Theta|D\rho|\,\sqrt{\mathcal{Q}}\,|D\mathbf Y|\notag\\
 &\leq C_K\sqrt{\mathcal{Q}}\,\sqrt\rho\,|D\mathbf Y|\notag\\
 &\leq \tfrac{\theta}{2}\rho |D\mathbf Y|^2 + C_K\mathcal{Q} .
\end{align}
Half of the term \( - \theta\rho|D\mathbf Y|^2\) furnished by
\eqref{eq:L0Q-strong} thus suffices to absorb the derivative term
in \eqref{eq:cutoff-cross}. In fact, the
bound for \(L_0\rho\) and \eqref{eq:cutoff-cross} give
\[
 	 -\theta\rho\abs{D\mathbf Y}^2 + \mathcal{Q} L_{0}\rho - 2a_{ij}\rho_i\mathcal{Q}_{j}
	 \leq - \tfrac{\theta}{2}\rho\abs{D\mathbf Y}^{2} + C_K\mathcal{Q} .
	\]
	Since \(\sqrt{\mathcal{Q}} = |\mathbf Y|\), we may use \eqref{eq:rho-estimates}
    to bound the factor \(\rho\sqrt{\mathcal{Q}}\) multiplying the terms
    which contain \(\beta_\varepsilon''\).
    Estimating the term \(C_K\mathcal{Q}\) by Lemma~\ref{lem:equivalence}
    and substituting in \eqref{eq:LrhoQ}, we obtain
    \begin{align}\label{eq:LrhoQ-estimate}
		L_{0}(\rho \mathcal{Q}) \leq {}&
 		-\nu_{2}\rho\left\lvert D^3u \right\rvert^2 + C_{K}(1 + \left| D^2u \right|^2)\notag\\
		&+\bigl(\beta_\varepsilon'(r) + \beta_\varepsilon'(s)\bigr)(-\rho \mathcal{Q} + C\rho)\notag\\
 		&+C_KM\bigl(\beta_\varepsilon''(r)\lvert Dr \rvert^{2}
		+\beta_\varepsilon''(s)| Ds |^2\bigr).
	\end{align}
 	We now multiply the sum of \eqref{eq:L0-penalties} and
    \eqref{eq:L0-gradient} by \(\gamma M\) and add the result to
    \eqref{eq:LrhoQ-estimate}. In choosing \(\gamma\), we have to
    distinguish between the terms involving the first and the
    second derivatives of the penalties. For \(w = r, s\), the coefficient of \(\beta_\varepsilon'(w)\) is bounded by
\[\begin{aligned}
 -\rho(\mathcal{Q} - C) + \gamma M(C-|Dw|^2) + C\gamma M
 &\leq - \rho \mathcal{Q} + C\rho + 2C\gamma M\\
 &\leq - \rho \mathcal{Q} + C(e^K + 2)\gamma M.
\end{aligned}\]
	Enlarge \(C_{K}\) to cover the preceding constants and take $\gamma \geq 1$
	so large that
	\begin{equation}\label{eq:gamma-choice}
		\theta\gamma \geq 2C_{K} + 2.
	\end{equation}
	Since \(M \geq 1\), for the Hessian terms we then obtain
	\begin{equation*}
 		C_{K}\left\lvert D^2u \right\rvert^2 - \theta\gamma M\lvert D^2u \rvert^2
 		\leq - \frac{\theta\gamma}2M\lvert D^2u \rvert^{2}, \,
	\end{equation*}
	and for the penalty terms convexity gives
	\begin{align*}
 		&(C_K - \theta\gamma)M
		\bigl(\beta_\varepsilon''(r)\left\lvert Dr \right\rvert^2
		+\beta_\varepsilon''(s)\bigl\lvert Ds \bigr\rvert^2\bigr)\\
 		\leq{}&-\frac{\theta\gamma}2M
		\bigl(\beta_\varepsilon''(r)\left\lvert Dr \right\rvert^2
		+\beta_\varepsilon''(s)| Ds |^2\bigr) \leq 0.
	\end{align*}
	Discarding the remaining nonpositive terms at \(\widehat x\), we conclude that
	\begin{align}\label{eq:interior-master}
 		0 \leq L_0 W \leq {}&
		-\frac\theta2\gamma M\left| D^2u \right|^{2}
 		+C_K\gamma M(1 + \left\lvert D^2u \right\rvert)\notag\\
 		&+\bigl(\beta_\varepsilon'(r) + \beta_\varepsilon'(s)\bigr)
 		(-\rho \mathcal{Q} + C_K\gamma M).
 	\end{align}
If \(\rho \mathcal{Q} \leq C_K\gamma M\) at \(\widehat x\), then by
\eqref{eq:W-def} and \eqref{eq:lower-order} we have
\[
 W(\widehat x) \leq (C_K + C_0 + C_0^2)\gamma M.
\]
Suppose now that \(\rho \mathcal{Q}>C_K\gamma M\) at \(\widehat x\).
Since \(\beta_\varepsilon'\geq0\), the last term in
\eqref{eq:interior-master} can be dropped. Dividing the resulting
inequality by \(\gamma M\) gives
\[
 \frac{\theta}{2}|D^2u(\widehat x)|^2
 \leq C_K\bigl(1+|D^2u(\widehat x)|\bigr).
\]
If \(|D^2u(\widehat x)|\geq1\), division by \(|D^2u(\widehat x)|\)
gives \(|D^2u(\widehat x)|\leq 4C_K/\theta\). Hence
\eqref{eq:Q-equivalence} bounds \(\mathcal{Q}(\widehat x)\) in terms of
\(K\) and the data. Since \(\rho\leq e^K\) and \(M\geq1\),
we obtain in both cases from \eqref{eq:lower-order} that
	\begin{equation}\label{eq:W-interior}
		W(\widehat x) \leq CM, \,
	\end{equation}
	where \(C\) depends only on the data and \(C_0\), since the argument
uses only the signs of \(\beta_\varepsilon'\) and \(\beta_\varepsilon''\).

	\emph{Step 3. The bound for \(M\).}
	Once the parameter \(\gamma\) is fixed, the three estimates
\eqref{eq:artificial-boundary}, \eqref{eq:boundary-W-bound} and
\eqref{eq:W-interior} give the same bound regardless of where
\(W\) attains its maximum. Thus we have
	\begin{equation}\label{eq:Wmax}
		\max_{\overline{\mathcal C_{1}^+}}W \leq CM.
	\end{equation}
We now compare this upper bound with the value of \(W\) at a point
\(x_0\) where \(\eta|D^2u|\) attains its maximum \(M\). Since
\(\eta^2\leq\rho\leq e^K\), the lower bound in
Lemma~\ref{lem:equivalence} gives
\begin{align}\label{eq:M-lower-bound}
 \rho(x_0)\mathcal{Q}(x_0)
 &\geq\lambda_0\rho(x_0)|D^2u(x_0)|^2-C\rho(x_0)\notag\\
 &\geq\lambda_0\eta(x_0)^2|D^2u(x_0)|^2-Ce^K
 \geq\lambda_0M^2-C_K .
\end{align}
	As the penalties and the gradient term are nonnegative, we have
	\(W \geq \rho \mathcal{Q}\). Combining \eqref{eq:Wmax} and \eqref{eq:M-lower-bound}, we find
 	\[
		\lambda_0M^{2} - C_{K} \leq W(x_{0}) \leq CM.
	\]
Completing the square, we obtain
\[
 \left(M - \dfrac{C}{2\lambda_0}\right)^2
 \leq\frac{C_K}{\lambda_{0}} + \frac{C^{2}}{4\lambda_{0}^2} .
\]
	On \(\mathcal C_{r_0}^+\), where \(\eta = 1\), we have
	\(\bigl\lvert D^2u \bigr\rvert \leq M\) by the definition of the
	maximum, and \eqref{eq:local-estimate} follows from the preceding bound.
\end{proof}

\section{Proof of the global estimate}\label{sec:global-proof}

In view of Proposition~\ref{prop:local}, it remains to estimate
the second derivatives on balls whose closures are contained in
\(\Omega\). To combine the two estimates, we shall choose the
boundary neighbourhoods and the radii of the interior balls
independently of the approximation of the data.

\subsection{The interior estimate}
We recall the interior estimate of \cite[Proposition~2.4, p.~212]{Koi21}.
Since the cutoff now has compact support in \(B_{2R}(x_*)\), we
can retain \(u_{nn}^2\) in the sum \(\sum_{i,j}u_{ij}^2\).
We give the calculation for the penalties in \ref{ass:beta},
whose slopes need not have a common upper bound.

\begin{lemma}[Interior estimate]\label{lem:interior-ball}
	Let \(B_{2R}(x_*)\Subset\Omega\), and suppose that \(u \in C^4(\Omega)\)
	solves \eqref{eq:main-problem} under the coefficient, obstacle and
	penalty conditions of Theorem~\ref{thm:global}. If the bound
	\eqref{eq:lower-order} holds, then we have
	\begin{equation}\label{eq:interior-ball-estimate}
		\sup_{B_{R}(x_*)}\left\lvert D^2u \right\rvert \leq C_R,
	\end{equation}
	where \(C_R\) depends only on $R$, the ellipticity constants, the
 	coefficient and data bounds, and the bound in
	\eqref{eq:lower-order}, and in particular it is independent of
 	$\varepsilon$ and of the penalty function.
\end{lemma}

\begin{proof}
Write \(\mathcal{Q}_{0}=|D^2u|^2\) in this proof and put \(r=u-\psi\)
and \(s=\varphi-u\). Differentiating
\(L_0u=f-cu-\beta_\varepsilon(r)+\beta_\varepsilon(s)\)
with respect to \(x_i\) and \(x_j\), we obtain
 	\begin{align*}
		L_0 u_{ij}
 		={}&(f - cu)_{ij}
		+a_{k\ell, i} u_{k\ell j} + a_{k\ell, j} u_{k\ell i}
		+a_{k\ell, ij}u_{k\ell}\\
		&-b_{k, i} u_{kj} - b_{k, j} u_{ki} - b_{k, ij}u_k\\
 		&-\beta_\varepsilon'(r)(u_{ij} - \psi_{ij})
		+\beta_\varepsilon'(s)(\varphi_{ij} - u_{ij})\\
		&-\beta_\varepsilon''(r)r_ir_{j} + \beta_\varepsilon''(s)s_is_j.
 	\end{align*}
In view of \eqref{eq:lower-order} and the bounds on the derivatives
of the coefficients and data up to order two, the first two lines
are bounded in absolute value by
\(C(1+| D^2u | + \left| D^3u \right|)\). To see how the terms
involving third derivatives can be absorbed, we first apply the
product rule to obtain
	\begin{equation*}
		L_0 \mathcal{Q}_{0} = 2u_{ij}L_{0} u_{ij}
		-2a_{k\ell}u_{ijk}u_{ij\ell}.
 	\end{equation*}
To estimate the terms containing derivatives of the coefficients, we
apply the Cauchy--Schwarz inequality and obtain
\begin{align*}
\sum_{j, \,k, \,\ell}\Big(\sum_i u_{ij}a_{k\ell, i}\Big)^{2}
 &\leq \sum_{j, k, \,\ell}
     \left(\sum_{i} u_{ij}^{2}\right)\left(\sum_i a_{k\ell, i}^{2}\right)\\
&= |D^2u|^{2}|DA|^2 .
\end{align*}
Exchanging the indices \(i\) and \(j\) in the second term and using
the preceding estimate, we obtain
\begin{equation*}\begin{aligned}
 2u_{ij}\big[a_{k\ell, i}u_{k\ell j} + a_{k\ell, j}u_{k\ell i}\big]
 &=4u_{ij}a_{k\ell, i}u_{k\ell j}\\
 &\leq 4|DA|\sqrt{\mathcal{Q}_{0}}\,|D^3u|\\
  &\leq \theta|D^3u|^2 + 4\theta^{-1}|DA|^2\mathcal{Q}_{0} .
\end{aligned}\end{equation*}
By ellipticity, the negative term in $L_{0} \mathcal{Q}_{0}$ is bounded above by
$ - 2\theta|D^3u|^2$, so that half of this bound suffices to absorb
the term containing third derivatives in the preceding inequality.
For the terms involving the first derivatives of the penalty we use
the identities
\begin{equation*}
 -2u_{ij}r_{ij} = |D^2\psi|^2 - \mathcal{Q}_{0}-|D^2r|^{2}
\end{equation*}
and
\begin{equation*}
  2u_{ij}s_{ij} = |D^2\varphi|^2 - \mathcal{Q}_{0}-|D^2s|^{2}.
\end{equation*}
Since the penalty derivatives are nonnegative, the final square in either
identity may be discarded when forming the upper bound, which leaves
	\begin{equation*}
		-2\beta_\varepsilon'(r)u_{ij}(u_{ij} - \psi_{ij})
		\leq - \beta_\eps'(r)(\mathcal{Q}_{0} - \bigl\lvert D^{2}\psi \bigr\rvert^{2}), \,
 	\end{equation*}
 	and
	\begin{equation*}
 		2\beta_\varepsilon'(s)u_{ij}(\varphi_{ij} - u_{ij})
 		\leq - \beta_\varepsilon'(s)(\mathcal{Q}_{0} - \lvert D^2\varphi \rvert^{2}).
	\end{equation*}
For the terms involving the second derivative of the penalty,
we apply the Cauchy--Schwarz inequality with \(w = r\) or \(w = s\)
to obtain
\[\begin{aligned}
 |u_{ij}w_iw_j|^{2} \leq \mathcal{Q}_{0}\sum_{i, j}w_i^2w_{j}^{2}
 =\mathcal{Q}_{0}\left(\sum_{i}w_{i}^2\right)^{2} = \mathcal{Q}_{0}|Dw|^{4}.
\end{aligned}\]
Taking square roots and using the convexity of the penalty,
we conclude from the preceding estimates that
	\begin{align}
		L_0 \mathcal{Q}_{0} \leq {}&-\theta| D^3u |^2 + C(1 + \mathcal{Q}_{0})
		-\bigl(\beta_\varepsilon'(r) + \beta_\varepsilon'(s)\bigr)(\mathcal{Q}_{0} - C)\notag\\
		&+2\sqrt{\mathcal{Q}_{0}}\bigl(\beta_\varepsilon''(r)\left| Dr \right|^{2}
		+\beta_\varepsilon''(s)\bigl\lvert Ds \bigr\rvert^{2}\bigr).
		\label{eq:ball-Q-differential}
	\end{align}
	
We choose the cutoff $\zeta(x) = \eta((x - x_*)/R)$, where
\(\eta \in C_c^\infty(B_{2})\) is a fixed function satisfying
\(0 \leq \eta \leq 1\) in \(B_2\) and \(\eta = 1\) on \(B_{1}\).
Differentiating the cutoff, we obtain
\[
 |D\zeta| \leq R^{-1}\norm{D\eta}_\infty
\]
and
\[
 |D^2\zeta| \leq R^{-2}\bigl\lVert D^{2}\eta \bigr\rVert_\infty .
\]
As in the boundary estimate, we denote by \(M\) the maximum of
\(\zeta|D^2u|\) over \(\overline{B_{2R}(x_*)}\), taking \(\rho = \zeta^2\)
in the present case. Since \(\zeta = 1\)
on \(B_R(x_*)\), the desired estimate is immediate if \(M < 1\),
and hence we may suppose that \(M \geq 1\). Recalling that \(\mathcal{Q}_{0} = |D^2u|^2\)
in the ball, we put
\begin{equation*}
 V = \zeta^2|D^2u|^2 + \gamma M\bigl(\overline{\beta_\varepsilon} + \underline{\beta_\varepsilon}+|Du|^2\bigr),
\end{equation*}
where \(\gamma \geq 1\) will be fixed in terms of \(R\) and the data.
At points where \(\rho > 0\) we have
\[
 \frac{|D\rho|^2}{\rho} = 4|D\zeta|^2 \leq C R^{-2}
\]
and
\[
 L_0\rho = 2\zeta L_{0}\zeta - 2a_{ij}\zeta_i\zeta_{j}.
\]
Consequently, by the derivative bounds for \(\zeta\) and the definition
of \(M\), we obtain
\[
 |L_0\rho| \leq C(R^{-1} + R^{-2})
\]
and
\[
 \rho\sqrt{\mathcal{Q}_{0}} = \zeta(\zeta\sqrt{\mathcal{Q}_{0}}) \leq M.
\]
	As $\left| D\mathcal{Q}_{0} \right| \leq 2\sqrt{\mathcal{Q}_{0}}\left\lvert D^3u \right\rvert$, the cross term obeys
 	\begin{align*}
 		-2a_{ij}\rho_i\partial_j \mathcal{Q}_{0}
 		&\leq4\Theta\bigl\lvert D\rho \bigr\rvert\sqrt{\mathcal{Q}_{0}}| D^3u |\\
		&\leq\frac\theta2\rho\lvert D^3u \rvert^2
		+C\frac{\bigl\lvert D\rho \bigr\rvert^{2}}{\rho}\mathcal{Q}_{0}.
	\end{align*}
	Combining this estimate with \eqref{eq:ball-Q-differential}
    and using the product rule, we therefore obtain
	\begin{align}
		L_{0}(\rho \mathcal{Q}_{0}) \leq {}&-\frac\theta2\rho| D^3u |^2
		+C_{R}(1+| D^2u |^2)\notag\\
		&+\bigl(\beta_\varepsilon'(r) + \beta_\varepsilon'(s)\bigr)(-\rho \mathcal{Q}_{0} + C\rho)\notag\\
		&+2M\bigl(\beta_\varepsilon''(r)\left\lvert Dr \right\rvert^2
		+\beta_\varepsilon''(s)\left| Ds \right|^{2}\bigr).
		\label{eq:ball-rhoQ}
	\end{align}
 	
	Add now \(\gamma M\) times \eqref{eq:L0-penalties} and
 	\eqref{eq:L0-gradient}, and choose $\gamma$ large enough that
	\(\theta\gamma \geq 2C_{R} + 4\), once \(C_{R}\) has been enlarged to take in the
	fixed constants in \eqref{eq:ball-rhoQ}. For the terms containing
	the second derivatives of the penalty we then have
	\begin{equation*}
		(2 - \theta\gamma)M
		\bigl(\beta_\varepsilon''(r)\lvert Dr \rvert^2
 		+\beta_\varepsilon''(s)\bigl\lvert Ds \bigr\rvert^{2}\bigr) \leq 0.
	\end{equation*}
	Moreover, since $M \geq 1$, the same choice of \(\gamma\) gives
 	\[
 		C_R\lvert D^2u \rvert^2 - \theta\gamma M\left| D^2u \right|^2
		\leq - \frac\theta2\gamma M\left\lvert D^2u \right\rvert^2.
	\]
	We retain the term \( - \rho \mathcal{Q}_{0}\) in the coefficients of
	\(\beta_\varepsilon'(r)\) and $\beta_\varepsilon'(s)$, since
	its sign will be used below at the maximum point. The remaining terms
	in each coefficient are bounded above by $C\rho + C\gamma M$,
	so that, as $0 \leq \rho \leq 1$ and \(\gamma M \geq 1\), we obtain
	\begin{align}
 		L_0 V \leq {}&-\frac\theta2\gamma M| D^2u |^2
 		+C_R\gamma M(1 + \left\lvert D^2u \right\rvert)\notag\\
		&+\bigl(\beta_\varepsilon'(r) + \beta_\varepsilon'(s)\bigr)
 		(-\rho \mathcal{Q}_{0} + C_R\gamma M).
		\label{eq:ball-W-master}
	\end{align}
	
Let \(\widehat x\) be a maximum point of \(V\) on
\(\overline{B_{2R}(x_*)}\), and keep \(C_R\) fixed at the value
used in \eqref{eq:ball-W-master}. If
\((\rho\mathcal{Q}_{0})(\widehat x) \leq C_R\gamma M\), a case which includes
\(\zeta(\widehat x) = 0\), then \eqref{eq:lower-order} gives
\[
 V(\widehat x) \leq (C_R + C_0 + C_0^2)\gamma M.
\]
Otherwise, \(\zeta(\widehat x) > 0\), so that the maximum is attained
in the open ball and \(L_0V(\widehat x) \geq 0\). Moreover, since
the coefficient of the sum of the penalty derivatives is now
negative, the monotonicity of the penalty gives
\[
 (\beta'_\varepsilon(r) + \beta'_\varepsilon(s))(-\rho \mathcal{Q}_{0} + C_R\gamma M) \leq 0.
\]
Dividing \eqref{eq:ball-W-master} by $\gamma M$, we obtain
	\begin{equation*}
		\frac\theta2\bigl\lvert D^2u(\widehat x) \bigr\rvert^2
		\leq C_{R}\bigl(1 + \bigl\lvert D^2u(\widehat x)\bigr\rvert\bigr).
	\end{equation*}
The resulting quadratic inequality bounds \(|D^2u(\widehat x)|\)
in terms of \(R\) and the data. Since \(M\geq1\), we obtain in
both cases, after increasing \(C_R\),
\[
 V(\widehat x)\leq C_R M
\]
by \eqref{eq:lower-order} and the choice of \(\gamma\).
To pass from the bound at \(\widehat x\) to a bound for \(M\),
let \(x_0\) be a point at which \(\zeta|D^2u|\) attains its
maximum. The points \(x_0\) and \(\widehat x\) need not coincide,
but in view of \(\rho \mathcal{Q}_{0} = \zeta^2|D^2u|^2\) we have
	\begin{equation}\label{eq:ball-W-close}
		M^{2} = \rho(x_0)\mathcal{Q}_{0}(x_0) \leq V(x_{0}) \leq \max V \leq C_RM.
 	\end{equation}
Dividing \eqref{eq:ball-W-close} by \(M\), which we have assumed
to be at least one, and using \(\zeta = 1\) on \(B_R(x_*)\), we obtain
\begin{equation*}
 \sup_{x \in B_R(x_*)}\left\lvert D^2u(x)\right\rvert
 \leq\max_{x \in \overline{B_{2R}(x_*)}}\zeta(x)\left\lvert D^2u(x)\right\rvert
 =M \leq C_R .
\end{equation*}
\end{proof}

\subsection{Completion of the proof}

We have so far differentiated the equation twice in the interior
and once along the boundary. The strong solution of
\eqref{eq:main-problem}, however, is only assumed to belong to
\(W^{2, p}(\Omega)\). We shall therefore apply the preceding
estimates to smooth solutions on the same domain and pass to
the limit with \(\varepsilon\) fixed.

\begin{proof}[Proof of Theorem~\ref{thm:global}]
Since \eqref{eq:one-dimensional-equation} gives the assertion for
\(n = 1\), we may suppose in what follows that \(n \geq 2\).

\emph{Step 1. Approximation on the fixed domain.}
For \(m=1,2,\ldots\) and \(g = a_{ij}, b_i, c, f, \varphi, \psi\), we denote by \(g^{(m)}\)
a mollification of a \(C^2\) extension of \(g\) across the boundary,
using the same extension for \(a_{ij}\) and \(a_{ji}\). The inequality \(\varphi\leq\psi\) may fail outside \(\overline\Omega\).
For \(x\) near \(\partial\Omega\) the convolution at \(x\) involves
values outside \(\Omega\), so we cannot infer that
\(\varphi^{(m)}(x)\leq\psi^{(m)}(x)\). We choose the radius of
mollification so small that for each of the above functions
\[
 \|g^{(m)}-g\|_{C^2(\overline\Omega)}\leq 1/m .
\]
Putting \(a_{ij}^m=a_{ij}^{(m)}\), \(A_m=(a_{ij}^m)\),
\(b^{(m)}=(b_1^{(m)},\ldots,b_n^{(m)})\) and \(f_m=f^{(m)}\),
we modify the remaining functions by constants, setting
\[
 c_m=c^{(m)}+\frac1m,\qquad
 \varphi_m=\varphi^{(m)}-\frac1m
 \qquad\text{and}\qquad
 \psi_m=\psi^{(m)}+\frac1m .
\]
Then \(c_m\geq c\geq0\) and \(\varphi_m\leq\varphi\leq\psi\leq\psi_m\)
on \(\overline\Omega\). In particular, at each \(x\in\partial\Omega\)
we have \(\varphi_m(x)\leq0\leq\psi_m(x)\). For \(\xi \in \mathbb R^n\), the Cauchy--Schwarz inequality gives
\begin{align*}
 \left|(a_{ij}^m - a_{ij})\xi_i\xi_j\right|
 &\leq\frac1m\sum_{i, j = 1}^n|\xi_i|\,|\xi_j|
 =\frac1m\left(\sum_{i = 1}^n|\xi_i|\right)^2
 \leq\frac nm|\xi|^2 .
\end{align*}
It follows from \eqref{eq:ellipticity} that for \(m \geq 2n/\theta\)
we have
\[
 \tfrac\theta2|\xi|^2 \leq (\theta - n/m)|\xi|^2
 \leq a_{ij}^m\xi_i\xi_j \leq (\Theta + n/m)|\xi|^2 \leq 2\Theta|\xi|^2.
\]

Suppose first that \(\beta\) agrees with an affine function
on \([T,\infty)\) for some \(T>0\). For \(0<s<1\) the translate \(t\mapsto\beta(t-s/m)\)
vanishes for \(t\leq0\), and is affine for \(t\geq T+1/m\).
We average these translates with a fixed nonnegative
\(j\in C_c^\infty((0,1))\) of integral one, setting
\begin{equation}\label{eq:beta-m-construction}
 \beta^m(t)=\int_0^1\beta(t-s/m)j(s)\,ds
 \qquad\text{and}\qquad
 \beta_\varepsilon^m(t)=\beta^m(t/\varepsilon).
\end{equation}
In particular, since \(s\) is positive on the support of \(j\),
\[
 \beta^m(t)=0\quad\text{for }t\leq0 .
\]
A change of variables gives the convolution formula
\[
 \beta^m(t)=m\int_{\mathbb R}\beta(r)j\bigl(m(t-r)\bigr)\,dr ,
\]
from which we see that \(\beta^m\in C^\infty(\mathbb R)\).
For its first two derivatives it is more convenient to use
\eqref{eq:beta-m-construction} directly. We have
\[
 (\beta^m)'(t)=\int_0^1\beta'(t-s/m)j(s)\,ds\geq0
\]
and
\[
 (\beta^m)''(t)=\int_0^1\beta''(t-s/m)j(s)\,ds\geq0 .
\]
Thus \(\beta^m\) satisfies \ref{ass:beta}, and
\((\beta^m)''(t)=0\) for \(t\geq T+1/m\). Finally, for
\(g=\beta,\beta',\beta''\) and \(R>0\), we have
\begin{align*}
 &\sup_{|t|\leq R}\left|\int_0^1g(t-s/m)j(s)\,ds-g(t)\right|\\
 \leq{}&\sup_{|t|\leq R}\int_0^1 |g(t-s/m)-g(t)|j(s)\,ds\\
 \leq{}&\sup_{\substack{|t|\leq R\\0\leq r\leq1/m}}|g(t-r)-g(t)|
 \longrightarrow0\quad\text{as }m\rightarrow\infty,
\end{align*}
since \(g\) is uniformly continuous on \([-R-1,R]\). Hence
\begin{equation}\label{eq:beta-m-C2-convergence}
 \beta^m \longrightarrow \beta\quad\text{in }C^2_{\rm loc}(\mathbb R), \quad\text{as }m \rightarrow \infty.
\end{equation}
We now replace \(A, b, c, f, \varphi, \psi\) in
\eqref{eq:main-problem} by \(A_m, b^{(m)}, c_m, f_m, \varphi_m, \psi_m\),
respectively, and \(\beta\) by \(\beta^m\). For each
\(0 < \varepsilon < 1\) and all sufficiently large \(m\),
Lemma~\ref{lem:smooth-penalized-problem} gives a unique solution
\begin{equation}\label{eq:temporary-smooth-solution}
  u_{m}^\varepsilon \in C^{4}(\Omega)\cap C^{3}(\overline\Omega).
\end{equation}
In the notation of \eqref{eq:lower-order}, Lemma~\ref{lem:lower-order}
gives
\begin{align*}
 &\|u_m^\varepsilon\|_\infty+\|Du_m^\varepsilon\|_\infty
   +\|\beta_\varepsilon^m(u_m^\varepsilon-\psi_m)\|_\infty
   +\|\beta_\varepsilon^m(\varphi_m-u_m^\varepsilon)\|_\infty
 \leq C_0.
\end{align*}
The preceding choices of \(A_m,c_m,\varphi_m,\psi_m\) ensure
that the same \(C_0\) works for all sufficiently large \(m\)
and all \(0<\varepsilon<1\).

\emph{Step 2. The Hessian bound for the smooth problems.}
We write \(u=u_m^\varepsilon\), suppress \(m\) in the equation,
and use \(\theta,\Theta\) for the common ellipticity bounds.
Let \(y=\boldsymbol\Phi(x)\) be one of the \(C^4\) charts flattening
\(\partial\Omega\). We write the Jacobian matrix as
\[
 D\boldsymbol\Phi=(\partial_{x_i}\Phi^k)_{k,i=1}^n ,
\]
with the derivatives of \(\Phi^k\) in the \(k\)-th row.
We shall write \(\widehat u = u\circ\boldsymbol\Phi^{-1}\) and
use the same notation for \(c, f, \varphi, \psi\). In differentiating
\(u(x) = \widehat u(y)\) twice, the terms in which both derivatives
fall on the same component of \(\boldsymbol\Phi\) contribute to
the first order coefficients. Indeed, by the chain rule we have
    \begin{equation}\label{eq:coordinate-first-derivative}
		u_{x_{i}} = \widehat u_{y_k}\Phi^k_{x_{i}}, \,
	\end{equation}
	and
	\begin{equation}\label{eq:coordinate-second-derivative}
 		u_{x_ix_j} = \widehat u_{y_ky_\ell}\Phi^{k}_{x_i}\Phi^\ell_{x_j}
		+\widehat u_{y_{k}}\Phi^k_{x_ix_{j}}.
	\end{equation}
Substituting \eqref{eq:coordinate-first-derivative} and
\eqref{eq:coordinate-second-derivative} in \(L_0u\), we obtain
\begin{align*}
 -a_{ij}u_{x_ix_j} + b_i u_{x_i}
 = - a_{ij}\Phi^{k}_{x_i}\Phi^{\ell}_{x_j}\widehat u_{y_ky_\ell}
 +\bigl(b_i\Phi^k_{x_i} - a_{ij}\Phi^k_{x_ix_j}\bigr)\widehat u_{y_k},
\end{align*}
where \(x = \boldsymbol\Phi^{-1}(y)\) and the derivatives of
\(\widehat u\) are evaluated at \(y\). Thus the coefficients of the
second derivatives are
	\begin{equation}\label{eq:transformed-A}
		\widehat a_{k\ell}(y)
		=\bigl(a_{ij}\Phi^{k}_{x_i}\Phi^\ell_{x_{j}}\bigr)
		(\boldsymbol\Phi^{-1}(y)), \,
	\end{equation}
	and those of the first derivatives become
 	\begin{equation}\label{eq:transformed-b}
		\widehat b_{k}(y)
 		=\bigl(b_i\Phi^{k}_{x_{i}} - a_{ij}\Phi^{k}_{x_ix_{j}}\bigr)
		(\boldsymbol\Phi^{-1}(y)).
 	\end{equation}
We denote the transformed matrix and drift by
\(\widehat A=(\widehat a_{k\ell})\) and \(\widehat b=(\widehat b_k)\),
respectively. Differentiating \eqref{eq:transformed-A} twice requires at most
third derivatives of the chart, whereas in \eqref{eq:transformed-b}
the term involving \(\Phi^k_{x_i x_j}\) gives rise to fourth
derivatives. Indeed, before composition with the inverse chart
we have
	\begin{align*}
		\partial_{x_{p}}\partial_{x_q}\bigl(a_{ij}\Phi^k_{x_{i} x_j}\bigr)
		={}&(a_{ij})_{x_{p} x_{q}}\Phi^{k}_{x_{i} x_j}
		+(a_{ij})_{x_{p}}\Phi^k_{x_{i} x_{j} x_q}\\
 		&+(a_{ij})_{x_{q}}\Phi^{k}_{x_{i} x_{j} x_p}
		+a_{ij}\Phi^{k}_{x_i x_j x_{p} x_q}.
	\end{align*}
Composition with \(\boldsymbol\Phi^{-1}\) requires only the
first two derivatives of the inverse chart. For example, using
\((\boldsymbol\Phi^{-1})^i\) for its \(i\)-th component and
\(x=\boldsymbol\Phi^{-1}(y)\), we have
\begin{align*}
 \partial_{y_p y_q}\widehat b_k(y)
 &=\partial_{x_i x_j}(\widehat b_k\circ\boldsymbol\Phi)(x)
       \,\partial_{y_p}(\boldsymbol\Phi^{-1})^i(y)
       \,\partial_{y_q}(\boldsymbol\Phi^{-1})^j(y)\\
 &\quad+\partial_{x_i}(\widehat b_k\circ\boldsymbol\Phi)(x)
                 \,\partial_{y_p y_q}(\boldsymbol\Phi^{-1})^i(y).
\end{align*}
The same formula holds for each \(\widehat a_{k\ell}\), so that
	\[
	 \| \widehat A \|_{C^{2}} + \lVert \widehat b \rVert_{C^2}
 	 \leq C\bigl(\bigl\lVert A \bigr\rVert_{C^{2}} + \left\lVert b \right\rVert_{C^{2}}\bigr), \,
	\]
 	where \(C\) depends on the chart and its inverse.

For the ellipticity bounds, taking \(x = \boldsymbol\Phi^{-1}(y)\)
in \eqref{eq:transformed-A}, we obtain
	\begin{align}
 		\theta| D\boldsymbol\Phi(x)^{\mathsf T}\xi |^2
		&\leq\widehat a_{k\ell}(y)\xi_k\xi_\ell
 		=a_{ij}(x)(D\boldsymbol\Phi(x)^{\mathsf T}\xi)_i
		(D\boldsymbol\Phi(x)^{\mathsf T}\xi)_{j}\notag\\
 		&\leq\Theta\left\lvert D\boldsymbol\Phi(x)^{\mathsf T}\xi \right\rvert^2.
		\label{eq:transformed-ellipticity}
 	\end{align}
 	For the lower inequality use the inverse chart to write
	\[
		\abs\xi
 		=| D\boldsymbol\Phi^{-1}(y)^{\mathsf T}
 			D\boldsymbol\Phi(x)^{\mathsf T}\xi |
		\leq\bigl\lVert D\boldsymbol\Phi^{-1}(y) \bigr\rVert_{\rm op}
		\left\lvert D\boldsymbol\Phi(x)^{\mathsf T}\xi \right\rvert.
	\]
Writing \(\|\cdot\|_{\rm op}\) for the operator norm, we infer from
\eqref{eq:transformed-ellipticity} that
\[
 \frac{\theta|\xi|^2}{\sup_y\|D\boldsymbol\Phi^{-1}(y)\|_{\rm op}^2}
 \leq\widehat a_{ij}(y)\xi_i\xi_j
 \leq\Theta|\xi|^2\sup_x\|D\boldsymbol\Phi(x)\|_{\rm op}^2.
\]
In choosing the support of \(\eta\) in \eqref{eq:explicit-cutoff}
we need a bound on the ratios of the mixed coefficients to the
normal one. Since \(\widehat a_{nn}\) is bounded below by the
least eigenvalue of \(\widehat A\), we obtain
\[
 \frac{(\sum_{i<n}\widehat a_{in}^{\,2})^{1/2}}{\widehat a_{nn}}
 \leq\frac{|\widehat A\mathbf e_n|}{\widehat a_{nn}}
 \leq\frac{\Theta}{\theta}\sup_x\|D\boldsymbol\Phi(x)\|_{\rm op}^2
             \sup_y\|D\boldsymbol\Phi^{-1}(y)\|_{\rm op}^2 .
\]
The right hand side is independent of \(m\), so on a given chart
we may fix \(\delta\) and \(r_0\) in the proof of
Proposition~\ref{prop:local} once for all \(m\) sufficiently large.

For \(P\in\partial\Omega\) fix a chart as above and write
\(y_0=\boldsymbol\Phi(P)\). Take \(0<h\leq1\) so small that
\(y_0+\overline{\mathcal C_h^+}\) lies in the image of the
closed domain in this chart. We shall estimate the Hessian on
\(U_P\cap\Omega\), where
\[
 U_P=\boldsymbol\Phi^{-1}\bigl(y_0+(B'_{hr_0}\times[0,hr_0))\bigr).
\]
For \(\xi\in\mathcal C_1^+\), putting \(S(\xi)=y_0+h\xi\),
we rescale the solution and both obstacles by the same factor,
\[
 v=h^{-2}\widehat u\circ S,\qquad
 \psi_h=h^{-2}\widehat\psi\circ S
 \qquad\text{and}\qquad
 \varphi_h=h^{-2}\widehat\varphi\circ S .
\]
Since \(\varphi\leq0\leq\psi\) on \(\partial\Omega\), we still have
\(\varphi_h\leq v=0\leq\psi_h\) on \(\Gamma_1\).
As for the two penalty terms, we have
\[
 h^2(v - \psi_h) = (\widehat u - \widehat\psi)\circ S
 \qquad\text{and}\qquad
 h^2(\varphi_h - v) = (\widehat\varphi - \widehat u)\circ S .
\]
In \eqref{eq:main-problem} we can therefore keep \(\varepsilon\)
unchanged if we replace \(\beta(t)\) by \(\beta(h^2t)\). The
latter function vanishes on \((-\infty,0]\), and its first two
derivatives are
\[
 h^2\beta'(h^2t)\geq0\qquad\text{and}\qquad h^4\beta''(h^2t)\geq0,
\]
as required in \ref{ass:beta}. Differentiating \(v=h^{-2}\widehat u\circ S\)
once and twice, respectively, we obtain
\[
 D\widehat u\circ S=hDv\qquad\text{and}\qquad D^2\widehat u\circ S=D^2v .
\]
Substituting these identities into the transformed equation and
evaluating the coefficients at \(y=S(\xi)\), we find
\begin{align*}
 &-\widehat a_{ij}(y)v_{\xi_i\xi_j}
       +h\widehat b_i(y)v_{\xi_i}+h^2\widehat c(y)v\\
 &\qquad+\beta\left(\frac{h^2(v-\psi_h)}{\varepsilon}\right)
          -\beta\left(\frac{h^2(\varphi_h-v)}{\varepsilon}\right)
       =\widehat f(y).
\end{align*}
At the corresponding point \(x=\boldsymbol\Phi^{-1}(y)\) the
upper penalty, for instance, is just
\[
 \beta\left(\frac{h^2(v(\xi)-\psi_h(\xi))}{\varepsilon}\right)
 =\beta_\varepsilon(u(x)-\psi(x)).
\]
The lower penalty is unchanged for the same reason. As for the
other two terms in \eqref{eq:lower-order}, we have
\[
 |v(\xi)|\leq h^{-2}C_0
 \quad\text{and}\quad
 |Dv(\xi)|=h^{-1}|D\boldsymbol\Phi^{-1}(y)^{\mathsf T}Du(x)|
 \leq h^{-1}\|D\boldsymbol\Phi^{-1}(y)\|_{\rm op}C_0 .
\]
Since \(h\) depends only on the chart and the point \(P\),
the constant in Proposition~\ref{prop:local} for \(v\) is independent
of \(m\) and \(\varepsilon\). For
\(\xi\in\mathcal C_{r_0}^+\), it follows that
\[
 |D^2\widehat u(S(\xi))|=|D^2v(\xi)|\leq C .
\]
Returning to \(x\) by \eqref{eq:coordinate-second-derivative},
we obtain on \(U_P\cap\Omega\)
\begin{equation}\label{eq:hessian-pullback-estimate}
 |D_{x}^2u| \leq C_{P}\bigl(|D^2v|+|D_{y}\widehat u|\bigr) \leq C'_P .
\end{equation}
Since the boundary is compact, we can choose \(U_{P_1}, \,\ldots, U_{P_\ell}\) covering the boundary.
The set \(F = \overline\Omega\setminus\bigcup_{j = 1}^\ell U_{P_j}\)
which remains to be covered is then compactly contained in \(\Omega\).
If \(F\ne\varnothing\), we choose \(R\) to be one third of the
distance from \(F\) to \(\partial\Omega\), that is,
\[
 R=\tfrac13\operatorname{dist}(F,\partial\Omega)
  =\tfrac13\inf\{|x-y|:x\in F,\ y\in\partial\Omega\}.
\]
With this choice \(\overline{B_{2R}(x)}\subset\Omega\) for every \(x\in F\).
Applying Lemma~\ref{lem:interior-ball} with this common radius gives
\begin{equation*}
 \sup_{x \in F}|D^2u(x)|
 \leq\sup_{x \in F}\sup_{B_R(x)}|D^2u| \leq C_R .
\end{equation*}
Combining this with \eqref{eq:hessian-pullback-estimate}, or using
\eqref{eq:hessian-pullback-estimate} alone when \(F = \varnothing\),
we obtain
\begin{equation}\label{eq:smooth-global-Hessian-bound}
 \|D^2u_m^\varepsilon\|_{L^\infty(\Omega)} \leq C .
\end{equation}
Since the covering is independent of \(m\) and \(\varepsilon\), we
may add the bounds for \(u_m^\varepsilon\) and \(Du_m^\varepsilon\)
in \eqref{eq:lower-order} to conclude that
\begin{equation}\label{eq:uniform-double-approximation}
 \sup_{m \geq m_0}\sup_{0 < \varepsilon < 1}\|u_{m}^\varepsilon\|_{W^{2, \,\infty}(\Omega)} \leq C ,
\end{equation}
where \(m_{0}\) suffices to secure the ellipticity bounds for \(A_{m}\).

\emph{Step 3. Passage to the given strong solution.}
We keep \(\varepsilon\) fixed throughout this step and let only
\(m\) tend to infinity. To obtain the lower limit in
\eqref{eq:limit-uniform-bound} below, we first choose a subsequence
along which the norms \(\|u_m^\varepsilon\|_{W^{2, \infty}(\Omega)}\)
converge to their lower limit. For any \(n<q<\infty\) and \(0 < \alpha < 1 - n/q\),
\eqref{eq:uniform-double-approximation} also bounds the solutions in
\(W^{2, q}(\Omega)\), which is compactly embedded in
\(C^{1, \alpha}(\overline\Omega)\). Moreover, since \(L^1(\Omega)\)
is separable, the bounded sequence of Hessians has a weak-star
convergent subsequence in \(L^\infty(\Omega)\). Passing to a common
subsequence, we thus find \(v^\varepsilon \in W^{2, \infty}(\Omega)\)
such that
    \begin{equation}\label{eq:approximation-strong-convergence}
		u_m^\varepsilon \longrightarrow v^\varepsilon
		\quad\text{in }C^{1, \,\alpha}(\overline\Omega), \quad\text{as }m \rightarrow \infty,
	\end{equation}
	and
 	\begin{equation}\label{eq:limit-W2infty}
 		D^2u_{m}^\eps\stackrel{*}{ \rightharpoonup }D^2v^\varepsilon
		\quad\text{in }L^\infty(\Omega), \quad\text{as }m \rightarrow \infty.
	\end{equation}
To see that the weak-star limit is indeed \(D^2v^\varepsilon\),
we take \(\zeta \in C_c^\infty(\Omega)\)
and integrate by parts to obtain
\[\begin{aligned}
 \lim_{m \rightarrow \infty}\int_\Omega (u_{m}^\varepsilon)_{ij}\zeta\,dx
 &=\lim_{m \rightarrow \infty}\int_\Omega u_{m}^\varepsilon\zeta_{ij}\,dx\\
 &=\int_\Omega v^\varepsilon\zeta_{ij}\,dx
=\int_\Omega(v^\varepsilon)_{ij}\zeta\,dx .
\end{aligned}\]
Since \(u_m^\varepsilon = 0\) on \(\partial\Omega\), we also have
\begin{equation*}
\sup_{\partial\Omega}|v^\varepsilon|
\leq\lVert u_m^\varepsilon - v^\varepsilon \rVert_{C(\overline\Omega)}
\longrightarrow 0, \quad\text{as }m \rightarrow \infty .
\end{equation*}
 	
We next verify convergence of the penalties. At this stage
\(\beta\) is still affine on \([T,\infty)\), and hence
\(\|\beta'\|_\infty<\infty\). In fact, the convergence of the
functions in \eqref{eq:beta-m-C2-convergence} is uniform on
the whole real line, since \eqref{eq:beta-m-construction} gives
\begin{align*}
 |\beta^m(t)-\beta(t)|
 &\leq \int_0^1|\beta(t-s/m)-\beta(t)|j(s)\,ds\\
 &\leq\frac{\|\beta'\|_\infty}{m}\int_0^1s\,j(s)\,ds
 \leq \frac{\|\beta'\|_\infty}{m}.
\end{align*}
For the upper penalty we can therefore write
\begin{align}
 &\|\beta_\varepsilon^m(u_m^\varepsilon-\psi_m)
               -\beta_\varepsilon(v^\varepsilon-\psi)\|_\infty\notag\\
 \leq{}&\|\beta_\varepsilon^m(u_m^\varepsilon-\psi_m)
               -\beta_\varepsilon(u_m^\varepsilon-\psi_m)\|_\infty\notag\\
 &+\|\beta_\varepsilon(u_m^\varepsilon-\psi_m)
               -\beta_\varepsilon(v^\varepsilon-\psi)\|_\infty\notag\\
 \leq{}&\frac{\|\beta'\|_\infty}{m}
       +\frac{\|\beta'\|_\infty}{\varepsilon}
       \bigl(\|u_m^\varepsilon-v^\varepsilon\|_\infty
                         +\|\psi_m-\psi\|_\infty\bigr)
 \longrightarrow0\quad\text{as }m\rightarrow\infty.
 \label{eq:upper-penalty-uniform-convergence}
\end{align}
Since \(\varepsilon\) is fixed, the factor \(1/\varepsilon\)
does not affect the limit in \eqref{eq:upper-penalty-uniform-convergence}.
For the lower penalty the change of sign in the argument leaves
the bound unchanged except for the obstacle term, and we obtain
\begin{align*}
 &\|\beta_\varepsilon^m(\varphi_m-u_m^\varepsilon)
                -\beta_\varepsilon(\varphi-v^\varepsilon)\|_\infty\\
 \leq{}&\frac{\|\beta'\|_\infty}{m}
       +\frac{\|\beta'\|_\infty}{\varepsilon}
          \bigl(\|u_m^\varepsilon-v^\varepsilon\|_\infty
                     +\|\varphi_m-\varphi\|_\infty\bigr)
 \longrightarrow0\quad\text{as }m\rightarrow\infty .
\end{align*}

For the second order term one can use \eqref{eq:limit-W2infty}
directly. Indeed, for \(\zeta \in L^1(\Omega)\) we write
\begin{align*}
 &\int_\Omega\bigl(a_{ij}^m(u_m^\varepsilon)_{ij}
                   -a_{ij}(v^\varepsilon)_{ij}\bigr)\zeta\,dx\\
 ={}&\int_\Omega(a_{ij}^m - a_{ij})(u_m^\varepsilon)_{ij}\zeta\,dx\\
 &+\int_\Omega\bigl((u_m^\varepsilon)_{ij}
              -(v^\varepsilon)_{ij}\bigr)a_{ij}\zeta\,dx .
\end{align*}
The absolute value of the first integral on the right is at most
\[
 \frac{n^2}{m}\|D^2u_m^\varepsilon\|_\infty\|\zeta\|_{L^1(\Omega)}
 \longrightarrow0\qquad\text{as }m \rightarrow \infty ,
\]
where we have used \eqref{eq:smooth-global-Hessian-bound}.
In the second integral the test function \(a_{ij}\zeta\) is
independent of \(m\) and belongs to \(L^1(\Omega)\), so that this
integral also tends to zero as \(m \rightarrow \infty\). All the remaining
terms converge uniformly by \eqref{eq:approximation-strong-convergence}
and the estimates for the penalties. Thus \(v^\varepsilon\)
solves \eqref{eq:main-problem} almost everywhere in \(\Omega\).

To identify the limit, set \(w=v^\varepsilon-u^\varepsilon\).
On the open set where \(w>0\), monotonicity gives
\[
 \beta_\varepsilon(v^\varepsilon-\psi)
     \geq\beta_\varepsilon(u^\varepsilon-\psi)
 \qquad\text{and}\qquad
 \beta_\varepsilon(\varphi-v^\varepsilon)
     \leq\beta_\varepsilon(\varphi-u^\varepsilon).
\]
Subtracting the two equations and using \(c\geq0\), we see that
\(w\in W^{2,p}(\Omega)\cap W^{1,p}_0(\Omega)\) satisfies
\begin{equation}\label{eq:strong-uniqueness-difference}
 L_{0} w \leq 0\quad\text{a.e. on }\{w > 0\}.
\end{equation}
When \(t > 0\), the closure of $\{w > t\}$ is contained in $\Omega$, since both
solutions vanish on the boundary, and the maximum estimate
\cite[Theorem~9.1]{GT01} applied to \(w - t\) on this set shows that
$w \leq t$ throughout $\Omega$. Letting \(t \rightarrow 0\) and repeating the argument with the
roles of the two solutions interchanged, we conclude that
$v^\varepsilon = u^\varepsilon$. Combining
\eqref{eq:approximation-strong-convergence} and
\eqref{eq:limit-W2infty} with weak-star lower semicontinuity now gives
\begin{equation}\label{eq:limit-uniform-bound}
 \|u^\varepsilon\|_{W^{2, \,\infty}(\Omega)}
 \leq\liminf_{m \rightarrow \infty}\|u_m^\varepsilon\|_{W^{2, \,\infty}(\Omega)} \leq C .
\end{equation}

Finally, let \(\beta\) be any penalty satisfying \ref{ass:beta},
and fix a solution \(u^\varepsilon\) as in the statement of the
theorem. Since \eqref{eq:lower-order} was proved directly for this
solution, we already have a bound on the arguments at which
\(\beta\) is evaluated. Thus it suffices to find a penalty which
agrees with \(\beta\) on this range and is affine for large
positive arguments. More precisely, we take
\[
 T = \frac{C_0 + \|\varphi\|_\infty + \|\psi\|_\infty + 1}{\varepsilon}.
\]
It follows from \eqref{eq:lower-order} that
\[
 \max\left\{\frac{u^\varepsilon - \psi}{\varepsilon},
            \frac{\varphi - u^\varepsilon}{\varepsilon}\right\} < T.
\]
We choose \(\chi \in C^\infty(\mathbb R)\) in such a way that
\(0 \leq \chi \leq 1\), \(\chi = 1\) on \((-\infty, T]\) and
\(\chi = 0\) on \([T + 1, \infty)\), and define
\[
 \widetilde\beta(t) = \int_0^t(t - s)\chi(s)\beta''(s)\,ds.
\]
Since \(\beta(0) = \beta'(0) = 0\), we have
\begin{equation*}
 \widetilde\beta(t) = \beta(t)\qquad(t \leq T)
\end{equation*}
and
\begin{equation*}
 \widetilde\beta''(t) = \chi(t)\beta''(t) \geq 0\qquad(t \in \mathbb R).
\end{equation*}
Since in addition \(\widetilde\beta''(t) = 0\) for \(t \geq T + 1\),
it follows that \(\widetilde\beta\) satisfies \ref{ass:beta} and
is affine on \([T + 1, \infty)\). Moreover, both scaled gaps lie below
\(T\), so that \(u^\varepsilon\) also solves the equation with \(\widetilde\beta\)
in place of \(\beta\). Although \(T\) depends on \(\varepsilon\),
the constant in \eqref{eq:limit-uniform-bound} is independent of
both \(T\) and \(\widetilde\beta\). Applying this estimate to
\(u^\varepsilon\), we therefore obtain \eqref{eq:global-estimate}
for the original penalty and every \(0 < \varepsilon < 1\).
\end{proof}

\begin{remark}\label{rem:penalized-existence}
The proof of Theorem~\ref{thm:global} also gives existence and
uniqueness for \eqref{eq:main-problem} under
\ref{ass:domain}--\ref{ass:beta}. Fix \(0<\varepsilon<1\).
Since the constant \(C_0\) in Lemma~\ref{lem:lower-order} depends
only on the data and is independent of the penalty, we can choose
\(T\) and construct \(\widetilde\beta\) as above before solving
either problem.

Applying Lemma~\ref{lem:smooth-penalized-problem} to the smooth
approximations of the data and of \(\widetilde\beta\) in Step~1,
we obtain solutions for which Step~2 gives
\eqref{eq:uniform-double-approximation}. In dimension one the same
bound follows from \eqref{eq:lower-order} and
\eqref{eq:one-dimensional-equation}. Passing to the limit as
\(m\to\infty\) in Step~3 gives a strong solution \(v^\varepsilon\)
of the truncated problem before any comparison with a given
solution is made. Applying \eqref{eq:lower-order} to
\(v^\varepsilon\), we obtain
\[
 \max\left\{\frac{v^\varepsilon-\psi}{\varepsilon},
            \frac{\varphi-v^\varepsilon}{\varepsilon}\right\}
 \leq T-\frac1\varepsilon<T .
\]
Thus both penalties are unchanged on replacing
\(\widetilde\beta\) by \(\beta\), and \(v^\varepsilon\) solves
\eqref{eq:main-problem}. The comparison in Step~3 now gives
uniqueness for the original problem.
\end{remark}

\medskip
\noindent\textbf{Author contributions.}
Both authors contributed equally to the research and the writing of this article.

\medskip
\noindent\textbf{Funding.}
Lili Du is supported by the National Natural Science Foundation of China
under Grants 12526202, 12671245 and 12631009.
Xu Tang is supported by the National Natural Science Foundation of China
under Grant 124B2012, the Postdoctoral Fellowship Program and China
Postdoctoral Science Foundation (BX20250058), and the China Postdoctoral
Science Foundation (2025M783083).

\medskip
\noindent\textbf{Data availability.}
No datasets were generated or analysed during the current study.

\medskip
\noindent\textbf{Competing interests.}
The authors declare no competing interests.

\medskip
\noindent\textbf{AI Declaration.}
OpenAI ChatGPT is used for English language polishing and verification of results. It was not used to generate the core mathematical results 
or proofs. The authors have manually reviewed all AI-assisted 
content and take full responsibility for the accuracy, completeness, 
and originality of the entire manuscript.

\end{document}